\documentclass[]{interact}
\usepackage{amsmath}
\allowdisplaybreaks[1]
\usepackage{epstopdf}
\usepackage[caption=false]{subfig}

\usepackage[longnamesfirst,sort]{natbib}
\bibpunct[, ]{(}{)}{;}{a}{,}{,}
\renewcommand\bibfont{\fontsize{10}{12}\selectfont}
\usepackage[colorlinks=true,linkcolor=blue,citecolor=blue,urlcolor=blue]{hyperref}

\theoremstyle{plain}
\newtheorem{theorem}{Theorem}[section]

\newtheorem{proposition}[theorem]{Proposition}

\theoremstyle{definition}
\newtheorem{definition}[theorem]{Definition}

\theoremstyle{remark}
\newtheorem{remark}{Remark}

\begin{document}

\title{Equilibrium life-cycle strategies under random risk aversion and habit formation}
\author{
\name{Qi Liu\textsuperscript{1,2}, Ning Wang\textsuperscript{3} and Qing Zhou\textsuperscript{1,2}}
\affil{
\textsuperscript{1}School of Mathematical Sciences, Beijing University of Posts and
Telecommunications, Beijing 100876, China\\
\textsuperscript{2}Key Laboratory of Mathematics and Information Networks (Beijing University of
Posts and Telecommunications), Ministry of Education, Beijing 100876, China\\
\textsuperscript{3}Research School of Finance, Actuarial Studies and Statistics,
Australian National University, Canberra ACT 2600, Australia\\[4pt]
\textbf{Corresponding author:} Qing Zhou; Email: \href{mailto:zqleii@bupt.edu.cn}{zqleii@bupt.edu.cn}
}
}

\maketitle

\begin{abstract}
Life-cycle models with habit formation often assume a fixed
risk-aversion coefficient. This paper examines how uncertainty
about risk aversion affects investment, consumption, and life
insurance decisions, and quantifies the welfare loss from
replacing random risk aversion with its mean.
Using the expected certainty equivalent framework of
\citet{Des23}, we formulate a time-inconsistent control problem
in which consumption habits depend on past consumption.
We establish a verification theorem and derive candidate
equilibrium strategies in semi-closed form under power utility.
For a two-point risk-aversion distribution with both values
greater than one, the associated coupled nonlinear system
admits a unique positive solution over the full planning horizon.
The candidate strategies are also shown to satisfy the conditions
of the verification theorem.
Numerical experiments illustrate how random risk aversion
and habit formation affect these decisions. In the scenarios
considered, a greater spread between the two risk-aversion
values, with the mean held fixed, increases the welfare loss
from using the strategy based on mean risk aversion.
\end{abstract}


\section{Introduction}
Optimal investment, consumption, and life insurance decisions
have been widely studied in life-cycle models. In his seminal paper,
\citet{Merton71} developed a continuous-time framework for
optimal consumption and portfolio choice. 
\citet{Richard75} subsequently extended this framework to
include life insurance and an uncertain
lifetime, allowing consumption, investment,
and life insurance decisions to be studied jointly.
\citet{Kra08} examined optimal consumption
and insurance decisions in a continuous-time multi-state
model, considering insurance against death and
income loss due to disability or unemployment.
\citet{Aase15} analysed optimal consumption in a life-cycle
model incorporating life insurance and pension contracts,
accounting for both financial market risk and mortality risk.
Subsequent studies have explored further extensions of
these models
(\citealp{Mousa16, Shen16, Wang21, Mousa24}).

The aforementioned studies on life-cycle planning assumed a constant risk-aversion coefficient. Relaxing the assumption of constant risk aversion, \citet{Ste23} studied joint consumption,
investment, and insurance decisions with a given
risk-aversion coefficient in each state.
Individuals may, however, be uncertain about their own
risk preferences.
Several studies, including \citet{Chetty06},
\citet{Bollerslev11}, and \citet{Burgaard20}, investigated the 
methods for estimating risk aversion. These works focus primarily on parameter estimation rather than dynamic optimization under preference uncertainty. 
To incorporate uncertainty about risk aversion into dynamic
decision-making, 
\citet{Des23} established an equilibrium framework with expected certainty equivalents to study a dynamic portfolio optimization problem involving random risk aversion. 
This approach has subsequently been applied to several
actuarial and financial problems.
For instance, \citet{Hammer24} studied equilibrium investment and life insurance under random risk aversion using the expected certainty equivalent framework. \citet{Wang25} investigated equilibrium investment strategies
for defined contribution pension plans under random risk aversion. \citet{ChenGuanLiang26} studied portfolio selection with belief-dependent risk aversion in regime-switching markets. \citet{Kang26} extended this framework to study insurers' reinsurance and
investment decisions under the Heston stochastic volatility model.
However, the above studies within the expected certainty
equivalent framework do not jointly examine investment,
intertemporal consumption, and life insurance decisions.  

Beyond uncertainty about risk aversion, consumption habits
also influence life-cycle decisions.
An individual's past consumption shapes her current
consumption needs. \citet{Detemple92} systematically characterized the existence of optimal consumption and portfolio policies under habit formation. \citet{Liu20} later jointly studied an individual's
optimal investment, consumption, and life insurance decisions under habit
formation. They derived explicit expressions for optimal strategies and examined how consumption habits affected these strategies. More recently, \citet{Wang24} further studied a wage earner's optimal consumption, investment and insurance strategies under smooth ambiguity, habit formation and biometric risks. They carried out numerical simulations to explore the impacts of habit formation on optimal policies. \citet{LiuYan26} investigated the optimal policies of a two-person household by incorporating the joint mortality risk and the consumption habit of the couple. For more discussions on habit formation, the readers are referred to related studies including \cite{Chen25} and \cite{Zhao25}.


The literature reviewed above has advanced the study of
random risk aversion and habit formation separately.
However, relatively few studies have brought these two
features together to examine their joint effects on
investment, consumption, and life insurance decisions.
This paper addresses this gap and makes three main
contributions.

First, we examine how uncertainty about risk aversion affects
life-cycle decisions for an agent with consumption habits.
The agent's consumption today affects both her current utility and
her future habits, while her life insurance choice affects
how much she leaves to her beneficiaries at death.
We use the expected certainty equivalent approach to account
for uncertainty about risk aversion when evaluating the
individual's life-cycle strategies. This extends the framework
of \citet{Des23} to the joint study of investment, consumption,
and life insurance decisions with habit formation.

Second, we establish a verification theorem for this life-cycle
problem and derive equilibrium strategies in semi-closed form
under power utility.
Unlike the self-financing investment problem of \citet{Des23},
where the first-order condition is linear in the investment
strategy, our model leads to nonlinear first-order conditions
for consumption and life insurance strategies.
The excess consumption and bequest terms have powers that
depend on risk aversion, so integration over the risk-aversion
distribution leads to implicit equations for the candidate
strategies.
These implicit equations involve unknown time-dependent
functions that satisfy a coupled nonlinear system of
differential equations depending on the strategies.
When the risk-aversion coefficient follows a two-point
distribution with support $\{\gamma_1,\gamma_2\}$, where
$1<\gamma_1<\gamma_2$, we have proved that the coupled nonlinear system has a unique
positive solution over the entire planning horizon.
We then apply the verification theorem to confirm that
the candidate investment, consumption, and life insurance
strategies are equilibrium strategies.

Finally, we examine the effects of random risk aversion
and habit formation on equilibrium life-cycle strategies
and quantify the welfare loss from choosing a strategy
based on expected risk aversion.
In the numerical scenarios considered, with mean risk aversion
held fixed, increasing the spread
between the two risk-aversion values increases the welfare loss and widens the differences
across habit parameter settings.
For fixed risk-aversion values,  the loss is higher when habits
decay faster and lower when current consumption has a
stronger influence on future habits.

The rest of this paper is structured as follows. Section \ref{sec2} develops models of the financial market, life insurance, habit formation, and wealth process. In Section \ref{sec3}, we formulate the optimization problem and establish
a verification theorem for the equilibrium strategies. Section \ref{sec4} derives candidate equilibrium strategies under power utility.
When the risk-aversion coefficient follows a two-point distribution,
we prove that the coupled system of nonlinear
ordinary differential equations admits a unique
positive solution. We then show that the candidate strategies satisfy
the conditions of the verification theorem. When risk aversion coefficient is constant, we derive explicit formulas for the equilibrium strategies. Section \ref{sec5} presents sensitivity analyses and examines the welfare loss from using expected risk aversion. Section \ref{sec6} concludes the paper.

\section{Model Formulation}\label{sec2}

In this study, we consider optimal investment, consumption, and life insurance decisions for an agent. Suppose that the time when the agent begins to work is $0$, and $T$ is a finite working time horizon. Let $(\Omega,\mathcal{F},\{\mathcal{F}_t\}_{t\in[0,T]},\mathbb{P})$ be a complete filtered probability space, where the filtration $\{\mathcal{F}_t\}_{t\in[0,T]}$ is right-continuous and $\mathbb{P}$-complete. All random variables and stochastic processes introduced below are defined on this probability space.

\subsection{Financial market}

We assume that the agent can invest her wealth in a financial market consisting of one risk-free asset and one risky asset. Let $S_0(t)$ be the time-$t$ price of the risk-free asset. It evolves according to
\[
	\mathrm{d}S_0{(t)}=r_0S_{0}(t)\mathrm{d}t, 
\]
where $S_{0}(0)=s_0>0$ and $r_0 > 0$ is a constant that represents the risk-free interest rate in the market. Let $S_1(t)$ be the price of the risky asset, which follows a geometric Brownian motion described by
\[
	\mathrm{d}S_1(t)=S_1(t)(\mu \mathrm{d}t+\sigma\mathrm{d}W(t)), 
\]
where $S_{1}(0)=s_1>0$, $W(t)$ is a standard Brownian motion with respect to
the filtration $\{\mathcal F_t\}_{t\in[0,T]}$, $\mu>r_0$ and $\sigma>0$ denote the instantaneous expected rate of return and volatility of the risky asset, respectively. Then the Sharpe ratio is denoted by $\theta := \frac{\mu - r_0}{\sigma} > 0$.

\subsection{Life insurance}
We consider an economic agent with an uncertain random lifetime. Let $\tau\in[0,+\infty)$ be a non-negative random variable defined on the probability space $(\Omega,\mathcal{F},\mathbb{P})$, which represents the time of death. It is supposed that $\tau$ is independent of the filtration $\{\mathcal{F}_t\}_{t\in[0,T]}$. Let $\lambda:[0,T]\to(0,\infty)$ be a continuous hazard function.
For $0\leq t\leq s\leq T$, the conditional survival probability
is given by
\[ 
     P(\tau > s \mid \tau > t) = e^{-\int_{t}^{s} \lambda(\mu) \mathrm{d}\mu}.
\]

The agent can purchase life insurance to hedge
against mortality risk. Let $p(t)$ denote the premium payment
rate and $\eta:[0,T]\to(0,\infty)$ be a continuous premium--payout
ratio function. If the agent
dies at time $t$, the insurance payout is $p(t)/\eta(t)$,
and the total bequest is $X(t)+\frac{p(t)}{\eta(t)}$, where $X(t)$ denotes her wealth at time $t$. We allow $p(t)$ to be negative, in which case the agent receives annuity income at rate $-p(t)$ while alive, in exchange for a reduction in her bequest.

\subsection{Habit formation}
Let $c = \{c(t): 0 \leq t \leq T\}$ denote the agent's consumption rate, which is adapted to $\{\mathcal{F}_t\}_{t\in[0,T]}$. Following \citet{Kra17} and \citet{Li21}, we assume the agent's preference exhibits internal habit formation. Define the habit level at time $t$ as
\[
	H(t)=:\mathrm{e}^{-at}H_0+b\int_0^t\mathrm{e}^{a(s-t)}c(s)\mathrm{d}s, 
\]
or equivalently
\begin{equation}\label{2.1}
	\mathrm{d}H(t)=(bc(t)-aH(t))\mathrm{d}t, 
\end{equation}
where $H_0$, $a$ and $b$ are all non-negative constants. $H_0$ represents the initial level of habit and its value is influenced by the level of social development. $a$ measures the persistence of past consumption and a lower $a$ implies greater persistence. $b$ is the scaling parameter that measures the agent's inclination to maintain the current level of consumption, a larger $b$ indicates a greater desire to sustain the current consumption level in the future. 

\subsection{Wealth process}

Let $X(t)$ denote the wealth of the agent at time $t$, $x_0$ denote her initial wealth. The dollar amount invested in the risky asset is $\pi(t)$ and the remaining wealth $X(t)-\pi(t)$ will be invested in the risk-free asset. Additionally, we assume that the agent earns income at rate $i(t)$ until the earlier of her retirement time $T$ and her time of death $\tau$.  $i(t)$ is supposed to be a deterministic, continuous function on $[0,T]$. The wealth process $X(t)$ then satisfies the following equation:
\begin{equation}
    \begin{aligned}
	\mathrm{d}X(t)=&\pi(t) \frac{\mathrm{d}S_1(t)}{S_1(t)} +[X(t)-\pi(t)]\frac{\mathrm{d}S_0(t)}{S_0(t)}
	+[i(t)-c(t)-p(t)]\mathrm{d}t   \\
	=&[\pi(t)(\mu-r_0)+X(t)r_0+i(t)-c(t)-p(t)]\mathrm{d}t+\sigma\pi(t)\mathrm{d}W(t),\label{3}
    \end{aligned}
\end{equation}
where $X(0)=x_0$, $t\in[0,\min\{T,\tau\}]$.

\section{Optimization problem and verification theorem}\label{sec3}

In this section, we formulate the investment, consumption,
and life insurance problem under random risk aversion and
habit formation. We then define equilibrium strategies
using a game-theoretic approach and establish a verification
theorem.

In a standard formulation, the objective of the agent is to choose
investment, consumption, and life insurance strategies that maximize
the expected discounted utility of excess consumption, bequest,
and terminal wealth. Suppose that the wealth and consumption habit
at time $t$ are $X(t)=x$ and $H(t)=h$.
Let $\alpha:=\{(\pi(s),c(s),p(s))\}_{0\leq s\leq T}$
denote an investment, consumption, and life insurance strategy.
The agent's optimization problem is:
\begin{equation}
	\begin{aligned}
	\sup_{\alpha} \mathbb{E}_{t,x,h} \biggl[&\int_{t}^{T \wedge \tau} \mathrm{e}^{-\rho (s - t)} u(c(s)-H^\alpha(s))\mathrm{d}s + \mathrm{e}^{-\rho (\tau - t)} u\biggl(X^\alpha(\tau)+\frac{p(\tau)}{\eta(\tau)}\biggr)\cdot\mathbb{I}_{\{\tau \leq T\}}  \\
	&+ \mathrm{e}^{-\rho (T - t)} u( X^\alpha(T) )\cdot\mathbb{I}_{\{\tau > T\}} \biggr], \label{4}
    \end{aligned}
\end{equation}
where $\mathbb{E}_{t,x,h}[\cdot]$ represents the conditional expectation given $X(t)=x$ and $H(t)=h$, $\rho>0$ is the agent's constant subjective discount rate, $T\wedge\tau = \min\{T, \tau\}$, $\mathbb{I}_{\{\cdot\}}$ represents the indicator function, $u(c(t)-H^\alpha(t))$ denotes the utility from excess consumption, $u(X^\alpha(\tau)+p(\tau)/\eta(\tau))$ represents the utility of bequest left to descendants if the agent dies at or before retirement, and $u(X^\alpha(T))$ is the utility derived from the wealth available for retirement in the case of being alive at $T$. The utility function $u$ is assumed to be strictly increasing
and strictly concave with respect to its argument. 

As shown in \citet{Liu26}, when mortality risk is independent of financial risk, (\ref{4}) with a random terminal time transforms into
\[
	\begin{aligned}
 	\sup_{\alpha}\mathbb{E}_{t,x,h}\biggl[&\int_t^T\mathrm{e}^{-\int_t^s(\rho+\lambda(\mu))\mathrm{d}\mu}\biggl(u(c(s)-H^\alpha(s))+\lambda(s)u\biggl(X^\alpha(s)+\frac{p(s)}{\eta(s)}\biggr)\biggr)\mathrm{d}s \\
 	&+\mathrm{e}^{-\int_t^T(\rho+\lambda(\mu))\mathrm{d}\mu}u(X^\alpha(T))\biggr].
    \end{aligned}
\]

An admissible investment, consumption, and life insurance
strategy is optimal if it attains the supremum in \eqref{4}.
Since $u$ is strictly increasing, maximizing expected discounted utility
is equivalent to maximizing its certainty equivalent.
Thus, the agent can equivalently maximize
\begin{equation}
 	\begin{aligned}
 		u^{-1}\Biggl(&\mathbb{E}_{t,x,h}\biggl[\int_t^T\mathrm{e}^{-\int_t^s(\rho+\lambda(\mu))\mathrm{d}\mu}\biggl(u(c(s)-H^\alpha(s))+\lambda(s)u\biggl(X^\alpha(s)+\frac{p(s)}{\eta(s)}\biggr)\biggr)\mathrm{d}s \\
 		&+\mathrm{e}^{-\int_t^T(\rho+\lambda(\mu))\mathrm{d}\mu}u(X^\alpha(T))\biggr]\Biggr),\label{6}
 	\end{aligned}
\end{equation}
where $u^{-1}(\cdot)$ denotes the inverse function of $u(\cdot)$.
 
In the following, we denote the utility function by $u^\gamma(\cdot)$ to highlight the dependence of $u$ on the risk aversion coefficient $\gamma$. For the objective functional (\ref{6}), we follow the study of \citet{Des23} and \citet{Wang25} to assume that the risk aversion coefficient $\gamma$ of the utility function $u^\gamma(\cdot)$ is a positive real-valued bounded random variable. For each value of $\gamma$, the utility function $u^\gamma(\cdot)$ is a strictly increasing, concave, and twice continuously differentiable function.

To maximize the certainty equivalent of the agent's utility with random risk aversion, we aim to maximize the objective functional below:
 \begin{equation}
 	\begin{aligned}
 		J^{\alpha}(t,x,h):=&\int (u^\gamma)^{-1}\Biggl(\mathbb{E}_{t,x,h}\biggl[\int_t^T\mathrm{e}^{-\int_t^s(\rho+\lambda(\mu))\mathrm{d}\mu}\biggl(u^\gamma(c(s)-H^\alpha(s)) \\
 		&+\lambda(s)u^\gamma\biggl(X^\alpha(s)+\frac{p(s)}{\eta(s)}\biggr)\biggr)\mathrm{d}s+\mathrm{e}^{-\int_t^T(\rho+\lambda(\mu))\mathrm{d}\mu}u^\gamma(X^\alpha(T))\biggr]\Biggr) \mathrm{d}\Gamma (\gamma ),\label{7}
 	\end{aligned}
 \end{equation}
 where $\Gamma$ denotes the cumulative distribution function (CDF) of the random variable $\gamma$, and the integral in (\ref{7}) is taken over the support of $\Gamma$. The CDF $\Gamma$ is a right-continuous monotone increasing function satisfying $\lim_{\gamma \to 0}\Gamma(\gamma)=0$ and $\lim_{\gamma \to \infty}\Gamma(\gamma)=1$. In addition, the random variable $\gamma$ is independent of the Brownian motions $W(t)$. 
 
The optimization problem of maximizing $J^\alpha(t,x,h)$
defined in \eqref{7} over all admissible strategies $\alpha$
is time-inconsistent because the conditional expected utilities
enter the objective through nonlinear transformations. To address this time inconsistency, we adopt a game-theoretic approach and characterize the equilibrium strategies through
the pseudo Hamilton--Jacobi--Bellman (HJB) equation satisfied
by the equilibrium value function.

For a given strategy $\alpha$ and risk-aversion coefficient
$\gamma$, let $y^{\alpha,\gamma}(t,x,h)$ denote the expected
discounted utility:
 \[
  \begin{aligned}
 y^{\alpha ,\gamma }(t, x, h):=&\mathbb{E}_{t,x,h}\biggl[\int_t^T\mathrm{e}^{-\int_t^s(\rho+\lambda(\mu))\mathrm{d}\mu}\biggl(u^\gamma(c(s)-H^\alpha(s)) \\
 &+\lambda(s)u^\gamma\biggl(X^\alpha(s)+\frac{p(s)}{\eta(s)}\biggr)\biggr)\mathrm{d}s+\mathrm{e}^{-\int_t^T(\rho+\lambda(\mu))\mathrm{d}\mu}u^\gamma(X^\alpha(T))\biggr].
\end{aligned}
 \]
 Therefore, the objective functional (\ref{7}) can be rewritten as
\begin{equation}
 J^{\alpha}(t, x, h):=\int(u^{\gamma})^{-1}(y^{\alpha, \gamma}(t, x, h)) \mathrm{d} \Gamma(\gamma). \label{8}
\end{equation}
In this paper, we consider the power utility function
\[
u^\gamma(z)=\frac{z^{1-\gamma}}{1-\gamma},
\qquad z>0,
\]
where $\gamma$ is the random risk-aversion coefficient introduced
above, with the additional assumption that $\gamma\neq1$ almost surely.
For each fixed value of $\gamma$, the inverse utility function
is given by
\[
(u^\gamma)^{-1}(v)
=\bigl((1-\gamma)v\bigr)^{\frac{1}{1-\gamma}},
\qquad (1-\gamma)v>0.
\]
For notational convenience, we write
\[
\iota^\gamma(v)
:=\frac{\mathrm{d}}{\mathrm{d}v}(u^\gamma)^{-1}(v)
=\bigl((1-\gamma)v\bigr)^{\frac{\gamma}{1-\gamma}}.
\]
 
 Following \citet{Des23} and \citet{Wang25}, we define
 admissible investment, consumption, and life insurance
 strategies as follows.
 \begin{definition}\label{def:admissible-control}
 	(Admissible control law). Fix an initial state $(t,x,h)\in[0,T]\times\mathbb R\times[0,\infty),$ a feedback control law $\alpha :=(\pi, c, p) :[0,T] \times \mathbb{R} \times \mathbb{R} \to \mathbb{R} \times \mathbb{R} \times \mathbb{R}$
 	is admissible if the following conditions hold:
 	\begin{enumerate}
 		\item $\alpha$ is continuous.
 		\item The state equations (\ref{3}) and (\ref{2.1}) under $\alpha$, with $(X^\alpha(t),H^\alpha(t))=(x,h)$,
 		admit a unique strong solution on $[t,T]$. 
 		\item  $c(s)-H^\alpha(s)>0$ for all $s\in[t,T]$ a.s.; $X^\alpha(s)+\frac{p(s)}{\eta(s)} > 0$ for all $s\in[t,T]$ a.s.; $X^\alpha(T) > 0$ a.s.
 		\item \(
 		\begin{aligned}[t]
 			\int (u^\gamma)^{-1}\biggl(&\mathbb{E}_{t,x,h}\biggl[\int_t^T\mathrm{e}^{-\int_t^s(\rho+\lambda(\mu))\mathrm{d}\mu}\biggl(u^\gamma(c(s)-H^\alpha(s)) +\lambda(s)u^\gamma\biggl(X^\alpha(s)+\frac{p(s)}{\eta(s)}\biggr)\biggr)\mathrm{d}s\\
            &+\mathrm{e}^{-\int_t^T(\rho+\lambda(\mu))\mathrm{d}\mu}u^\gamma(X^\alpha(T))\biggr]\biggr) \mathrm{d}\Gamma (\gamma ) < \infty.
 		\end{aligned} 
 		\)
 	\end{enumerate}
 	The set of admissible control laws is denoted by $\Pi$.
 \end{definition}

 We next define an equilibrium control law.
\begin{definition}\label{def:equilibrium-control}
	(Equilibrium control law, cf. \citealp{Bjo17}). Consider an admissible control law $\hat{\alpha}$ (informally viewed as a candidate equilibrium law). Choose an arbitrary control law $\alpha \in \Pi$ and a fixed real number $\epsilon> 0$. Fix an arbitrarily chosen initial point $(t,x,h)$ and define the control law $\alpha_\epsilon$ by
	\[
	\alpha_{\epsilon}(s,y,z) :=
	\begin{cases}
		\alpha & \text{for } (s,y,z) \in [t,t+\epsilon) \times \mathbb{R} \times \mathbb{R}, \\
		\hat{\alpha} & \text{for } (s,y,z) \in [t+\epsilon,T) \times \mathbb{R} \times \mathbb{R}.
	\end{cases}
	\]
    If
	\[
	\liminf_{\epsilon \to 0^+}
	\frac{J^{\hat{\alpha}}(t,x,h)
		-J^{\alpha_\epsilon}(t,x,h)}{\epsilon}
	\ge 0, \quad \forall \alpha \in \Pi,
	\]
	then $\hat{\alpha}$ is referred to as an equilibrium control law.
\end{definition}	
 Corresponding to the equilibrium law $\hat{\alpha}$, we define the equilibrium value function $V$ by
\[
V(t,x,h) := J^{\hat{\alpha}}(t,x,h).
\]

Based on Definition \ref{def:equilibrium-control}, the agent's aim is to maximize the objective functional (\ref{8}) by finding the equilibrium investment, consumption, and life insurance strategies. For convenience, we introduce $C^{1,2,1}(\mathcal{Q}):=\{\psi(t,x,h)|\psi$ is once continuously differentiable in $t$, $h$ and twice continuously differentiable in $x$ on $\mathcal{Q}\}$.
Now, we define the differential operator: for any $\psi(t,x,h)\in C^{1,2,1}(\mathcal{Q})$ and $\alpha :=(\pi, c, p)$, 
\[
	\mathcal{A}^\alpha \psi(t,x,h) = [\pi (\mu-r_0)+xr_0+i(t)-c-p]\psi_x(t,x,h) + (bc-ah)\psi_h(t,x,h) +\frac{1}{2}\sigma^2\pi^2\psi_{xx}(t,x,h),
\]
where $\psi_x(t,x,h)$, $\psi_h(t,x,h)$ and $\psi_{xx}(t,x,h)$ denote the corresponding partial derivatives of $\psi(t,x,h)$.

Moreover, similar to Definition 5.1 in \citet{Bjo17}, Definition 3.4 in \citet{Des23} and Definition 3 in \citet{Wang25}, we introduce the definition of the space $L^2(X^\alpha,H^\alpha)$ as follows to formulate the verification theorem.

\begin{definition}\label{def:L2-space}
	($L^2$-space, cf.\ Definition~5.1 in \citealp{Bjo17}). Consider an arbitrary admissible control $\alpha \in \Pi$. A function $f : \mathbb{R}_+ \times \mathbb{R} \times \mathbb{R} \to \mathbb{R}$ is said to belong to the space $L^2(X^\alpha,H^\alpha)$ if it satisfies the condition
	\[
		\mathbb{E}_{t,x,h}\biggl[\int_{t}^{T} \bigl| f_x(s,X^{\alpha}(s),H^{\alpha}(s))\sigma \pi(s)  \bigr|^2 ds \biggr] < \infty, 
	\]
	for every $(t,x,h)$. Here, $f_x$ denotes the partial derivative of $f$ with respect to $x$.
\end{definition}

We then provide a verification theorem to characterize the equilibrium strategies.

\begin{theorem}\label{thm:verification-3.4}
	(Verification theorem). Assume that there exist functions $U \in C^{1,2,1}$, $Y^{\gamma} \in C^{1,2,1}$ for all $\gamma$, such that
	\begin{equation}\label{10}
		\begin{aligned}
		U_t(t,x,h)=\inf_{\alpha} \biggl\{ &-\mathcal{A}^\alpha U(t,x,h) + K_t(t,x,h)+\mathcal{A}^\alpha K(t,x,h)\\
		  &- \int \iota^{\gamma}(Y^{\gamma}(t,x,h)) \biggl(Y_t^{\gamma}(t,x,h)+\mathcal{A}^\alpha Y^{\gamma}(t,x,h)+u^{\gamma}(c-h)\\
		  &+\lambda(t)u^{\gamma}\biggl(x+\frac{p}{\eta(t)}\biggr)-(\rho+\lambda(t))Y^{\gamma}(t,x,h) \biggr) \mathrm{d}\Gamma(\gamma) \biggr\}
	    \end{aligned}
	\end{equation}
	and
	\begin{equation}\label{11}
		Y_t^{\gamma}(t,x,h) =-\mathcal{A}^{\hat{\alpha}} Y^{\gamma}(t,x,h)+(\rho+\lambda(t))Y^{\gamma}(t,x,h) -u^{\gamma}(\hat{c}-h)-\lambda(t)u^{\gamma}\biggl(x+\frac{\hat{p}}{\eta(t)}\biggr),
	\end{equation}
	where $K(t,x,h) = \int (u^{\gamma})^{-1}\bigl(Y^{\gamma}(t,x,h)\bigr) \mathrm{d}\Gamma(\gamma) \in C^{1,2,1}$ and
	\begin{equation}\label{12}
		\begin{aligned}
			\hat{\alpha}=\arg\inf_{\alpha} \biggl\{ &-\mathcal{A}^\alpha U(t,x,h) + K_t(t,x,h)+\mathcal{A}^\alpha K(t,x,h)-\int \iota^{\gamma}(Y^{\gamma}(t,x,h)) \biggl(Y_t^{\gamma}(t,x,h) \\
			&+\mathcal{A}^\alpha Y^{\gamma}(t,x,h)+u^{\gamma}(c-h)+\lambda(t)u^{\gamma}\biggl(x+\frac{p}{\eta(t)}\biggr)-(\rho+\lambda(t))Y^{\gamma}(t,x,h) \biggr) \mathrm{d}\Gamma(\gamma) \biggr\}
		\end{aligned}
	\end{equation}
	with boundary conditions
	\begin{equation}\label{13}
		U(T,x,h) = x, \quad \text{and} \quad Y^{\gamma}(T,x,h) = u^{\gamma}(x) \text{ for all } \gamma. 
	\end{equation}
	Furthermore, assume that $U$, $K$, and $Y^{\gamma}$ for all $\gamma$ belong to the space $L^2(X^{\hat{\alpha}},H^{\hat{\alpha}})$. 
	Then $\hat{\alpha}$ is an equilibrium control, and we have 
    \[
		V(t,x,h) = U(t,x,h), \quad y^{\hat{\alpha},\gamma}(t,x,h) = Y^{\gamma}(t,x,h) \text{ for all } \gamma. 
	\]
\end{theorem}
\begin{proof}
The proof is given in Appendix~\ref{sec:appA1} of the supplementary material.
\end{proof}

\begin{remark}
	Our model extends the investment problem studied by \citet{Des23} to include intermediate consumption, habit formation, and life insurance. For this life-cycle problem, Theorem 3.4 gives sufficient conditions for a candidate strategy to be an equilibrium strategy and identifies the corresponding equilibrium value function.
\end{remark}
Before ending this section, we provide a more explicit expression of the pseudo HJB equation (\ref{10}) to characterize the equilibrium strategies. Using $K(t,x,h) = \int (u^{\gamma})^{-1}\bigl(Y^{\gamma}(t,x,h)\bigr) \mathrm{d}\Gamma(\gamma)$, we have 
\[
\begin{aligned}
	K_t(t, x, h) = &\int \iota^\gamma\bigl(Y^\gamma(t, x, h)\bigr) Y_t^\gamma(t, x, h) \mathrm{d}\Gamma(\gamma),\\
	K_x(t, x, h) = &\int \iota^\gamma\bigl(Y^\gamma(t, x, h)\bigr) Y_x^\gamma(t, x, h) \mathrm{d}\Gamma(\gamma),\\
	K_h(t, x, h) = &\int \iota^\gamma\bigl(Y^\gamma(t, x, h)\bigr) Y_h^\gamma(t, x, h) \mathrm{d}\Gamma(\gamma),\\
	K_{xx}(t, x, h) = &\int \iota^\gamma\bigl(Y^\gamma(t, x, h)\bigr) Y_{xx}^\gamma(t, x, h) \mathrm{d}\Gamma(\gamma)+ \int (\iota^\gamma)'\bigl(Y^\gamma(t, x, h)\bigr)\bigl(Y_x^\gamma(t, x, h)\bigr)^2 \mathrm{d}\Gamma(\gamma),
\end{aligned}
\]
where $(\iota^\gamma)'$ denotes the derivative of $\iota^\gamma$. Thus, the pseudo HJB (\ref{10}) can be rewritten as 
\begin{equation}\label{15}
	\begin{aligned}
		U_t(t,x,h)=\inf_{\alpha} \biggl\{ &-\mathcal{A}^\alpha U(t,x,h) +\frac{1}{2}\sigma^2\pi^2\int (\iota^\gamma)'\bigl(Y^\gamma(t, x, h)\bigr)\bigl(Y_x^\gamma(t, x, h)\bigr)^2 \mathrm{d}\Gamma(\gamma)\\
		& - \int \iota^{\gamma}(Y^{\gamma}(t,x,h)) \biggl(u^{\gamma}(c-h)+\lambda(t)u^{\gamma}\biggl(x+\frac{p}{\eta(t)}\biggr)\\
		&-(\rho+\lambda(t))Y^{\gamma}(t,x,h) \biggr) \mathrm{d}\Gamma(\gamma) \biggr\}. 
	\end{aligned}
\end{equation}
\section{Equilibrium strategies to the optimization problem}\label{sec4}

In this section, we investigate the equilibrium investment, consumption and life insurance strategies based on Theorem \ref{thm:verification-3.4}. The first-order conditions for the minimization in
(\ref{15}) are given by
\begin{equation}\label{16}
\begin{aligned}
	0&=(\mu-r_0)U_{x}(t,x,h)+\sigma^2\pi U_{xx}(t,x,h)-\sigma^2\pi \int (\iota^\gamma)'\bigl(Y^\gamma(t, x, h)\bigr)\bigl(Y_x^\gamma(t, x, h)\bigr)^2 \mathrm{d}\Gamma(\gamma),\\
	0&=-U_{x}(t,x,h)+b U_{h}(t,x,h)+\int \iota^\gamma\bigl(Y^\gamma(t, x, h)\bigr)\frac{\partial u^\gamma(c-h)}{\partial c}\mathrm{d}\Gamma(\gamma), \\
	0&=-U_{x}(t,x,h)+\int \iota^\gamma\bigl(Y^\gamma(t, x, h)\bigr)\lambda(t) \frac{\partial u^\gamma\bigl(x+\frac{p}{\eta(t)}\bigr)}{\partial p}\mathrm{d}\Gamma(\gamma).\\
\end{aligned}
\end{equation}
Inspired by \cite{Des23}, we set $U(t,x,h) = \int (u^{\gamma})^{-1}\bigl(Y^{\gamma}(t,x,h)\bigr) \mathrm{d}\Gamma(\gamma)$, and obtain
\begin{equation}\label{17}
\begin{aligned}
	U_t(t, x, h) = &\int \iota^\gamma\bigl(Y^\gamma(t, x, h)\bigr) Y_t^\gamma(t, x, h) \mathrm{d}\Gamma(\gamma),\\
	U_x(t, x, h) = &\int \iota^\gamma\bigl(Y^\gamma(t, x, h)\bigr) Y_x^\gamma(t, x, h) \mathrm{d}\Gamma(\gamma),\\
    U_h(t, x, h) = &\int \iota^\gamma\bigl(Y^\gamma(t, x, h)\bigr) Y_h^\gamma(t, x, h) \mathrm{d}\Gamma(\gamma),\\
	U_{xx}(t, x, h) = &\int \iota^\gamma\bigl(Y^\gamma(t, x, h)\bigr) Y_{xx}^\gamma(t, x, h) \mathrm{d}\Gamma(\gamma)
	+ \int (\iota^\gamma)'\bigl(Y^\gamma(t, x, h)\bigr)\bigl(Y_x^\gamma(t, x, h)\bigr)^2 \mathrm{d}\Gamma(\gamma).
\end{aligned}
\end{equation}
Using $u^{\gamma}(\cdot) = \frac{1}{1-\gamma}(\cdot)^{1-\gamma}$ and substituting (\ref{17}) into (\ref{16}), we have
\begin{equation}\label{18}
	\begin{aligned}
		&(\mu-r_0)\int \iota^\gamma\bigl(Y^\gamma(t, x, h)\bigr) Y_x^\gamma(t, x, h) \mathrm{d}\Gamma(\gamma)+\sigma^2\pi \int \iota^\gamma\bigl(Y^\gamma(t, x, h)\bigr) Y_{xx}^\gamma(t, x, h) \mathrm{d}\Gamma(\gamma)=0,\\
		&-\int \iota^\gamma\bigl(Y^\gamma(t, x, h)\bigr) Y_x^\gamma(t, x, h) \mathrm{d}\Gamma(\gamma)+b \int \iota^\gamma\bigl(Y^\gamma(t, x, h)\bigr) Y_h^\gamma(t, x, h) \mathrm{d}\Gamma(\gamma)\\
		&+\int \iota^\gamma\bigl(Y^\gamma(t, x, h)\bigr)(c-h)^{-\gamma}\mathrm{d}\Gamma(\gamma)=0, \\
		&-\int \iota^\gamma\bigl(Y^\gamma(t, x, h)\bigr) Y_x^\gamma(t, x, h) \mathrm{d}\Gamma(\gamma)+\int \iota^\gamma\bigl(Y^\gamma(t, x, h)\bigr)\frac{\lambda(t)}{\eta(t)}\Bigl(x+\frac{p}{\eta(t)}\Bigr)^{-\gamma}\mathrm{d}\Gamma(\gamma)=0.\\
	\end{aligned}
\end{equation}

Inspired by the works of \cite{Richard75} and \cite{Liu20}, we attempt to guess the following ansatz:
\begin{equation}\label{20}
	Y^\gamma(t,x,h) =\frac{1}{1-\gamma}\bigl(g^\gamma(t)\bigr)^\gamma (x+A(t)+B(t)h)^{1-\gamma},
\end{equation}
where, for each admissible $\gamma$, $g^\gamma(t):[0,T]\to(0,\infty)$ and $A(t),B(t):[0,T]\to\mathbb{R}$ are deterministic functions satisfying terminal conditions $g^\gamma(T)=1$, $A(T)=0$, and $B(T)=0$. We emphasize that the superscript $\gamma$ on $g^\gamma(t)$ denotes dependence on the risk-aversion parameter $\gamma$, rather than a power; any exponent outside parentheses, as in $\bigl(g^\gamma(t)\bigr)^\gamma$, denotes an ordinary power. We work on the domain $\mathcal D =
\left\{
(t,x,h)\in[0,T]\times\mathbb{R}\times\mathbb{R}_+:
x+A(t)+B(t)h>0
\right\}$, which ensures that (\ref{20}) and its derivatives are well defined.

Based on this ansatz, the partial derivatives with respect to the corresponding variables are obtained as follows:
\begin{equation}\label{21}
\begin{aligned}	
	Y_t^\gamma(t,x,h) =& \frac{\gamma}{1-\gamma}\bigl(g^\gamma(t)\bigr)^{\gamma-1} g_t^\gamma(t) (x+A(t)+B(t)h)^{1-\gamma}\\
	&+\bigl(g^\gamma(t)\bigr)^{\gamma}(x+A(t)+B(t)h)^{-\gamma}(A_{t}(t)+B_{t}(t)h), \\
	Y_x^\gamma(t,x,h) =& \bigl(g^\gamma(t)\bigr)^\gamma (x+A(t)+B(t)h)^{-\gamma},\\
	Y_h^\gamma(t,x,h) =& \bigl(g^\gamma(t)\bigr)^\gamma (x+A(t)+B(t)h)^{-\gamma}B(t),\\
	Y_{xx}^\gamma(t,x,h) =& -\gamma \bigl(g^\gamma(t)\bigr)^\gamma (x+A(t)+B(t)h)^{-\gamma-1}.
\end{aligned}
\end{equation}
Substituting (\ref{20}) and (\ref{21}) into (\ref{18}) yields
	\begin{align}
		&(\mu-r_0)\int
		\bigl(g^\gamma(t)\bigr)^{\frac{\gamma}{1-\gamma}}
		\mathrm{d}\Gamma(\gamma)
		-\sigma^2\pi\int
		\gamma\bigl(g^\gamma(t)\bigr)^{\frac{\gamma}{1-\gamma}}
		\bigl(x+A(t)+B(t)h\bigr)^{-1}
		\mathrm{d}\Gamma(\gamma)
		=0,
		\notag\\
		&\int\biggl[
		\bigl(g^\gamma(t)\bigr)^{\frac{\gamma^2}{1-\gamma}}
		\Bigl(\frac{c-h}{x+A(t)+B(t)h}\Bigr)^{-\gamma}
		-(1-bB(t))
		\bigl(g^\gamma(t)\bigr)^{\frac{\gamma}{1-\gamma}}
		\biggr]\mathrm{d}\Gamma(\gamma)
		=0,
		\label{eq:21.1b}\\
		&\int\biggl[
		\bigl(g^\gamma(t)\bigr)^{\frac{\gamma^2}{1-\gamma}}
		\frac{\lambda(t)}{\eta(t)}
		\Bigl(x+\frac{p}{\eta(t)}\Bigr)^{-\gamma}
		\bigl(x+A(t)+B(t)h\bigr)^\gamma
		-\bigl(g^\gamma(t)\bigr)^{\frac{\gamma}{1-\gamma}}
		\biggr]\mathrm{d}\Gamma(\gamma)
		=0.
		\label{eq:21.1c}
	\end{align}
Thus, the candidate equilibrium investment strategy becomes
\begin{equation}\label{22.1}
		\hat{\pi}(t,x,h,\Gamma)=\frac{\mu-r_0}{\sigma^{2}} \cdot \frac{x+A(t)+B(t)h}{\varepsilon(t, \Gamma)},
\end{equation}
with
\begin{equation}\label{23}
	\varepsilon(t, \Gamma)=\frac{\int \bigl(g^{\gamma}(t)\bigr)^{\frac{\gamma}{1-\gamma}} \gamma \mathrm{d}\Gamma(\gamma)}{\int \bigl(g^{\gamma}(t)\bigr)^{\frac{\gamma}{1-\gamma}} \mathrm{d}\Gamma(\gamma)}.
\end{equation}
To solve (\ref{eq:21.1b}), we define
\[
k(t,x,h,\Gamma)
:=
\frac{c(t,x,h,\Gamma)-h}
{x+A(t)+B(t)h}.
\]
On the state domain $\mathcal D$, the effective wealth $x+A(t)+B(t)h$ is strictly positive. Together with the admissibility condition $c(t,x,h,\Gamma)-h>0$, this implies that $k(t,x,h,\Gamma)>0$. (\ref{eq:21.1b}) can then be written as
\begin{equation}\label{eq:consumption-root}
	\int \bigl(g^\gamma(t)\bigr)^{\frac{\gamma^2}{1-\gamma}}
	(k(t,x,h,\Gamma))^{-\gamma}\mathrm{d}\Gamma(\gamma)
	=
	(1-bB(t))
	\int \bigl(g^\gamma(t)\bigr)^{\frac{\gamma}{1-\gamma}}
	\mathrm{d}\Gamma(\gamma).
\end{equation}
For the analysis below, we assume that the random risk-aversion parameter $\gamma$ takes values in a compact subset of $(0,\infty)\setminus\{1\}$ and that, for every $t\in[0,T]$,
\[
\int
\bigl(g^\gamma(t)\bigr)^{\frac{\gamma^2}{1-\gamma}}
 \mathrm{d}\Gamma(\gamma)<\infty,
\quad
\int
\bigl(g^\gamma(t)\bigr)^{\frac{\gamma}{1-\gamma}}
 \mathrm{d}\Gamma(\gamma)<\infty.
\]

Fix $t\in[0,T]$ and the risk-aversion distribution $\Gamma$. \eqref{eq:consumption-root} depends on the current state
$(x,h)$ only through the positive ratio $k(t,x,h,\Gamma)$. We therefore define
\[
\Phi(t,k,\Gamma)
:=
\int
\bigl(g^\gamma(t)\bigr)^{\frac{\gamma^2}{1-\gamma}}
k^{-\gamma}
 \mathrm{d}\Gamma(\gamma),
\quad k>0.
\]
Then \eqref{eq:consumption-root} can be written as
\begin{equation}\label{eq:consumption-root1}
	\Phi(t,k,\Gamma)
	=
	\bigl(1-bB(t)\bigr)
	\int
	\bigl(g^\gamma(t)\bigr)^{\frac{\gamma}{1-\gamma}}
	 \mathrm{d}\Gamma(\gamma).
\end{equation}
We first assume that $1-bB(t)>0$, which will be verified below from the explicit solution of $B(t)$. Differentiating $\Phi(t,k,\Gamma)$ with respect to $k$ gives
\[
\frac{\partial\Phi(t,k,\Gamma)}{\partial k}
=
-\int
\gamma
\bigl(g^\gamma(t)\bigr)^{\frac{\gamma^2}{1-\gamma}}
k^{-\gamma-1}
 \mathrm{d}\Gamma(\gamma)
<0.
\]
Consequently, $\Phi(t,\cdot,\Gamma)$ is continuous and strictly
decreasing on $(0,\infty)$. Moreover, under the preceding assumptions,
\[
\lim_{k\to0^+}\Phi(t,k,\Gamma)=+\infty,
\quad
\lim_{k\to+\infty}\Phi(t,k,\Gamma)=0.
\]
The right-hand side of \eqref{eq:consumption-root1} is finite and strictly
positive, so the continuity, strict monotonicity, and limits established
above imply that the equation has a unique solution $k>0$.
For fixed $t$ and $\Gamma$, the equation for $k$ is the same for every
admissible state $(x,h)$. We therefore write
$k(t,x,h,\Gamma)=\varphi(t,\Gamma)$, where $\varphi(t,\Gamma)$ satisfies
\begin{equation}\label{eq:phi-characterization}
	\int \bigl(g^\gamma(t)\bigr)^{\frac{\gamma^2}{1-\gamma}}
	\bigl(\varphi(t,\Gamma)\bigr)^{-\gamma}\,\mathrm{d}\Gamma(\gamma)
	=
	(1-bB(t))
	\int \bigl(g^\gamma(t)\bigr)^{\frac{\gamma}{1-\gamma}}
	\,\mathrm{d}\Gamma(\gamma).
\end{equation}
Substituting $\varphi(t,\Gamma)$ into the definition of $k$ gives the
following candidate equilibrium consumption strategy:
\begin{equation}\label{eq:optimal-consumption}
	\hat{c} (t,x,h,\Gamma)
	=
	h+\varphi(t,\Gamma)
	\bigl(x+A(t)+B(t)h\bigr).
\end{equation}

We next turn to the life-insurance decision and define 
\[
m(t,x,h,\Gamma)
:=
\frac{x+p(t,x,h,\Gamma)/\eta(t)}
{x+A(t)+B(t)h}.
\]
On the state domain $\mathcal D$, the effective wealth $x+A(t)+B(t)h$ is strictly positive. Together with the admissibility condition $x+p(t,x,h,\Gamma)/\eta(t)>0$, this implies that $m(t,x,h,\Gamma)>0$. With this notation, \eqref{eq:21.1c} becomes
\begin{equation}\label{eq:insurance-root}
	\int
	\bigl(g^\gamma(t)\bigr)^{\frac{\gamma^2}{1-\gamma}}
	(m(t,x,h,\Gamma))^{-\gamma}\mathrm{d}\Gamma(\gamma)
	=
	\frac{\eta(t)}{\lambda(t)}
	\int
	\bigl(g^\gamma(t)\bigr)^{\frac{\gamma}{1-\gamma}}
	\mathrm{d}\Gamma(\gamma).
\end{equation}
By the definition of $\Phi$, the left-hand side of \eqref{eq:insurance-root}
is $\Phi(t,m,\Gamma)$. The right-hand side is finite and strictly positive,
so the same argument as for the consumption equation shows that \eqref{eq:insurance-root} has a unique solution $m>0$. For fixed $t$ and $\Gamma$, the equation for $m$ is the same for
every admissible state $(x,h)$. We may therefore write
$m(t,x,h,\Gamma)=\zeta(t,\Gamma)$, where $\zeta(t,\Gamma)$ satisfies
\begin{equation}\label{eq:zeta-characterization}
	\int \bigl(g^\gamma(t)\bigr)^{\frac{\gamma^2}{1-\gamma}}
	\bigl(\zeta(t,\Gamma)\bigr)^{-\gamma}\,\mathrm{d}\Gamma(\gamma)
	=
	\frac{\eta(t)}{\lambda(t)}
	\int \bigl(g^\gamma(t)\bigr)^{\frac{\gamma}{1-\gamma}}
	\,\mathrm{d}\Gamma(\gamma).
\end{equation}
Consequently, the candidate equilibrium insurance-premium rate is
\begin{equation}\label{eq:optimal-insurance}
	\hat{p}(t,x,h,\Gamma)= \eta(t) \bigl[
	\zeta(t,\Gamma)\bigl(x+A(t)+B(t)h\bigr)-x \bigr].
\end{equation}
Substituting (\ref{20}), (\ref{21}), (\ref{22.1}), (\ref{eq:optimal-consumption}) and (\ref{eq:optimal-insurance}) into (\ref{11}) and simplifying, we obtain
\begin{equation}\label{24}
	\begin{aligned}	
		&x\biggl\{g^\gamma_{t}(t)+\frac{1-\gamma}{\gamma}g^\gamma(t)\bigl(M^{\gamma}(t,\Gamma)+r_0+\eta(t)\bigr)+\frac{1}{\gamma}\bigl(g^\gamma(t)\bigr)^{1-\gamma}\Bigl((\varphi(t,\Gamma))^{1-\gamma}+\lambda(t)(\zeta(t,\Gamma))^{1-\gamma}\Bigr)\biggr\}\\
		&+\biggl\{\frac{1-\gamma}{\gamma}g^\gamma(t)A_t(t)+A(t)\biggl[g^\gamma_{t}(t)+\frac{1-\gamma}{\gamma}g^\gamma(t)M^{\gamma}(t,\Gamma)+\frac{1}{\gamma}\bigl(g^\gamma(t)\bigr)^{1-\gamma}\bigl((\varphi(t,\Gamma))^{1-\gamma}\\
		&+\lambda(t)(\zeta(t,\Gamma))^{1-\gamma}\bigr)\biggr]+\frac{1-\gamma}{\gamma}g^\gamma(t)i(t)\biggr\}+h\biggl\{\frac{1-\gamma}{\gamma}g^\gamma(t)B_t(t)+B(t)\biggl[g^\gamma_{t}(t)\\
		&+\frac{1-\gamma}{\gamma}g^\gamma(t)M^{\gamma}(t,\Gamma)+\frac{1}{\gamma}\bigl(g^\gamma(t)\bigr)^{1-\gamma}\bigl((\varphi(t,\Gamma))^{1-\gamma}+\lambda(t)(\zeta(t,\Gamma))^{1-\gamma}\bigr)\biggr]\\
		&+\frac{1-\gamma}{\gamma}g^\gamma(t)(b-a)B(t)-\frac{1-\gamma}{\gamma}g^\gamma(t)\biggr\}=0,
	\end{aligned}
\end{equation}
where 
\begin{equation}\label{25.1}
	\begin{aligned}	
		&M^{\gamma}(t,\Gamma)=\frac{(\mu-r_0)^2}{\sigma^{2}\varepsilon(t, \Gamma)}-(1-bB(t))\varphi(t,\Gamma)-\eta(t)\zeta(t,\Gamma)-\frac{\gamma(\mu-r_0)^2}{2\sigma^{2}\varepsilon^2(t, \Gamma)}-\frac{\rho+\lambda(t)}{1-\gamma}.\\
	\end{aligned}
\end{equation}
Here, the superscript $\gamma$ on $M^\gamma(t,\Gamma)$ indicates dependence on the risk-aversion parameter $\gamma$, rather than denoting a power.
Further, we can decompose (\ref{24}) into three equations with respect to the terms of $x$, the constant term $1$ and $h$. We then simplify to obtain:
\[
\begin{aligned}
		&g^\gamma_{t}(t)+\frac{1-\gamma}{\gamma}\bigl(M^{\gamma}(t,\Gamma)+r_0+\eta(t)\bigr)g^\gamma(t)+\frac{\bigl(g^\gamma(t)\bigr)^{1-\gamma}}{\gamma}\Bigl((\varphi(t,\Gamma))^{1-\gamma}+\lambda(t)(\zeta(t,\Gamma))^{1-\gamma}\Bigr)=0,\\
		&\frac{1-\gamma}{\gamma}g^\gamma(t)A_t(t)-\frac{1-\gamma}{\gamma}g^\gamma(t)(r_0+\eta(t))A(t)+\frac{1-\gamma}{\gamma}g^\gamma(t)i(t)=0,\\
		&\frac{1-\gamma}{\gamma}g^\gamma(t)B_t(t)+\frac{1-\gamma}{\gamma}g^\gamma(t)(b-a-r_0-\eta(t))B(t)-\frac{1-\gamma}{\gamma}g^\gamma(t)=0.
\end{aligned}
\]
That is,
\begin{align}
	&g^\gamma_{t}(t)+\frac{1-\gamma}{\gamma}\bigl(M^{\gamma}(t,\Gamma)+r_0+\eta(t)\bigr)g^\gamma(t)+\frac{1}{\gamma}\bigl(g^\gamma(t)\bigr)^{1-\gamma}\Bigl((\varphi(t,\Gamma))^{1-\gamma} \notag \\
	&+\lambda(t)(\zeta(t,\Gamma))^{1-\gamma}\Bigr)=0, \quad \text{with} \quad g^{\gamma}(T)=1, \label{26}\\
	&A_t(t)-(r_0+\eta(t))A(t)+i(t)=0, \quad \text{with} \quad A(T)=0, \label{27}\\
	&B_t(t)+(b-a-r_0-\eta(t))B(t)-1=0, \quad \text{with} \quad B(T)=0. \label{28}
\end{align}
The solution of (\ref{27}) and (\ref{28}) can be given by
\begin{align}
    &A(t) =\int_t^T i(s)\mathrm{e}^{-\int_t^s r_0+\eta(u)\mathrm{d}u}\mathrm{d}s, \label{30}\\
	&B(t)=-\int_t^T\mathrm{e}^{\int_t^s b-a-r_0-\eta(u)\mathrm{d}u}\mathrm{d}s. \label{31}
\end{align}
Since the integrand in (\ref{31}) is strictly positive, we have $B(t)<0$ for $t\in[0,T)$ and $B(T)=0$. Therefore, $B(t)\leq0$ on $[0,T]$. Combined with $b\geq 0$, this yields $1-bB(t)\geq 1>0$ for $t\in[0,T]$,
thus confirming the earlier assumption $1-bB(t)>0$.

It remains to determine the coefficient functions $g^\gamma(t)$.
\eqref{26}, together with \eqref{23},
\eqref{eq:phi-characterization},
\eqref{eq:zeta-characterization}, and \eqref{25.1},
forms a coupled nonlinear system for the family $\{g^\gamma\}$,
subject to the terminal conditions $g^\gamma(T)=1$.
The coupling arises because $\varepsilon(t,\Gamma)$,
$\varphi(t,\Gamma)$, and $\zeta(t,\Gamma)$ depend on the unknown
coefficient functions $g^\gamma(t)$.

For a general distribution $\Gamma$, solving this coupled system and
establishing the existence of a continuous positive solution on
$[0,T]$ are challenging. Moreover, the candidate controls
constructed from such a solution must be shown to be admissible
and to satisfy the remaining assumptions of
Theorem \ref{thm:verification-3.4}.
Following the approach in \citet{Des23} and \citet{Wang25},
we therefore consider two-point and one-point distributions of
$\gamma$ in the subsequent subsections.
For a two-point distribution, the $\Gamma$-integrals reduce to
finite sums, yielding a finite-dimensional coupled nonlinear
ordinary differential equation (ODE) system. A one-point distribution further simplifies the system.

\subsection{Special case with two possible risk aversions}
Suppose that the risk-aversion coefficient $\gamma$ takes
two values $\gamma_1$ and $\gamma_2$ with probabilities
$p_1,p_2>0$, respectively, where $p_1+p_2=1$.
Throughout this subsection, we assume $1<\gamma_1<\gamma_2$.
The restriction $\gamma_1>1$ is used to establish the
uniform bounds in Appendix \ref{sec:appB} that ensure the existence
of a positive solution on $[0,T]$.
Then \eqref{23} becomes
\begin{equation}\label{33}
\varepsilon(t, \Gamma)=\frac{p_{1}\bigl(g^{\gamma_{1}}(t)\bigr)^{\frac{\gamma_{1}}{1-\gamma_{1}}} \gamma_{1}+p_{2}\bigl(g^{\gamma_{2}}(t)\bigr)^{\frac{\gamma_{2}}{1-\gamma_{2}}} \gamma_{2}}{p_{1}\bigl(g^{\gamma_{1}}(t)\bigr)^{\frac{\gamma_{1}}{1-\gamma_{1}}}+p_{2}\bigl(g^{\gamma_{2}}(t)\bigr)^{\frac{\gamma_{2}}{1-\gamma_{2}}}}.
\end{equation}
In particular,
\[
\gamma_1<\varepsilon(t,\Gamma)<\gamma_2,
\]
whenever $g^{\gamma_1}(t)$ and $g^{\gamma_2}(t)$ are positive. Under the two-point distribution, (\ref{eq:phi-characterization}) becomes
\begin{equation}\label{eq:phi-two-point}
	\begin{aligned}
		&p_1\bigl(g^{\gamma_1}(t)\bigr)^{\frac{\gamma_1^2}{1-\gamma_1}}
		(\varphi(t,\Gamma))^{-\gamma_1}
		+p_2\bigl(g^{\gamma_2}(t)\bigr)^{\frac{\gamma_2^2}{1-\gamma_2}}
		(\varphi(t,\Gamma))^{-\gamma_2}\\
		=&(1-bB(t))
		\left[p_1\bigl(g^{\gamma_1}(t)\bigr)^{\frac{\gamma_1}{1-\gamma_1}}
		+p_2\bigl(g^{\gamma_2}(t)\bigr)^{\frac{\gamma_2}{1-\gamma_2}}\right].
	\end{aligned}
\end{equation}
Similarly, (\ref{eq:zeta-characterization}) becomes
\begin{equation}\label{eq:zeta-two-point}
	\begin{aligned}
		p_1\bigl(g^{\gamma_1}(t)\bigr)^{\frac{\gamma_1^2}{1-\gamma_1}}
		(\zeta(t,\Gamma))^{-\gamma_1}
		+p_2\bigl(g^{\gamma_2}(t)\bigr)^{\frac{\gamma_2^2}{1-\gamma_2}}
		(\zeta(t,\Gamma))^{-\gamma_2}
		=\frac{\eta(t)}{\lambda(t)}
		\left[p_1\bigl(g^{\gamma_1}(t)\bigr)^{\frac{\gamma_1}{1-\gamma_1}}
		+p_2\bigl(g^{\gamma_2}(t)\bigr)^{\frac{\gamma_2}{1-\gamma_2}}\right].
	\end{aligned}
\end{equation}
For fixed positive and finite $g^{\gamma_1}(t)$ and $g^{\gamma_2}(t)$, the left-hand sides of (\ref{eq:phi-two-point}) and (\ref{eq:zeta-two-point}) are continuous and strictly decreasing in their respective positive arguments, tending to $+\infty$ as the argument decreases to zero and to zero as the argument tends to $+\infty$. Since the right-hand sides are positive constants for fixed $t$, (\ref{eq:phi-two-point}) and (\ref{eq:zeta-two-point}) admit unique positive solutions $\varphi(t,\Gamma)$ and $\zeta(t,\Gamma)$, respectively. 

For $i=1,2$, setting $\gamma=\gamma_i$ in \eqref{26} and multiplying by $\gamma_i\bigl(g^{\gamma_i}(t)\bigr)^{\gamma_i-1}$ yields
\begin{equation}\label{eq:g-two-point-system1}
	\begin{aligned}
		\frac{\mathrm{d}}{\mathrm{d}t}
		\bigl(g^{\gamma_1}(t)\bigr)^{\gamma_1}
		=&-(1-\gamma_1)
		\bigl(M^{\gamma_1}(t,\Gamma)+r_0+\eta(t)\bigr)
		\bigl(g^{\gamma_1}(t)\bigr)^{\gamma_1}\\
		&-(\varphi(t,\Gamma))^{1-\gamma_1}
		-\lambda(t)(\zeta(t,\Gamma))^{1-\gamma_1},
		\quad \bigl(g^{\gamma_1}(T)\bigr)^{\gamma_1}=1,
	\end{aligned}
\end{equation}
and
\begin{equation}\label{eq:g-two-point-system2}
	\begin{aligned}
	\frac{\mathrm{d}}{\mathrm{d}t}
	\bigl(g^{\gamma_2}(t)\bigr)^{\gamma_2}
		=&-(1-\gamma_2)
		\bigl(M^{\gamma_2}(t,\Gamma)+r_0+\eta(t)\bigr)
		\bigl(g^{\gamma_2}(t)\bigr)^{\gamma_2}\\
		&-(\varphi(t,\Gamma))^{1-\gamma_2}
		-\lambda(t)(\zeta(t,\Gamma))^{1-\gamma_2},
		\quad \bigl(g^{\gamma_2}(T)\bigr)^{\gamma_2}=1,
	\end{aligned}
\end{equation}
where $M^{\gamma_i}(t,\Gamma)$ is given by (\ref{25.1}) with $\gamma=\gamma_i$, $i=1,2$, and $\varepsilon(t,\Gamma)$, $\varphi(t,\Gamma)$, and $\zeta(t,\Gamma)$ are determined by
(\ref{33}), (\ref{eq:phi-two-point}), and (\ref{eq:zeta-two-point}), respectively. The following proposition establishes the existence and uniqueness of a positive solution to
(\ref{eq:g-two-point-system1})--(\ref{eq:g-two-point-system2}) on $[0,T]$.

\begin{proposition}\label{prop:two-point-coefficients}
Under the assumptions of this subsection, the system
	\eqref{eq:g-two-point-system1}--\eqref{eq:g-two-point-system2},
	with $\varepsilon$, $\varphi$, and $\zeta$ defined by
	\eqref{33}--\eqref{eq:zeta-two-point},
	admits a unique positive solution
	$(g^{\gamma_1},g^{\gamma_2})\in C^1([0,T];(0,\infty)\times(0,\infty))$.
	Furthermore, $g^{\gamma_1}$, $g^{\gamma_2}$,
	$\varphi(\cdot,\Gamma)$, and $\zeta(\cdot,\Gamma)$
	are bounded above and away from zero on $[0,T]$.
\end{proposition}
\begin{proof}
The proof is given in Appendix~\ref{sec:appB} of the supplementary material.
\end{proof}

To confirm that our ansatz yields an equilibrium strategy, we need to verify that the candidate controls are admissible and that the assumptions of the verification theorem are satisfied. This is done in the following proposition.
\begin{proposition}\label{prop:two-point-equilibrium}
	Under the assumptions of
	Proposition~\ref{prop:two-point-coefficients},
	the candidate controls given in
	\eqref{22.1}, \eqref{eq:optimal-consumption}, and
	\eqref{eq:optimal-insurance} are admissible,
	and the assumptions of Theorem~\ref{thm:verification-3.4} are satisfied.
\end{proposition}
\begin{proof}
The proof is given in Appendix~\ref{sec:appC} of the supplementary material.
\end{proof}
Therefore, the controls in \eqref{22.1}, \eqref{eq:optimal-consumption}, and
\eqref{eq:optimal-insurance}
form an equilibrium strategy by
Theorem~\ref{thm:verification-3.4}.
\begin{remark}\label{remark3}
	As pointed out in \cite{Des23} and \cite{Wang25}, the two-point case
	may be extended to discrete distributions of the risk-aversion
	coefficient with finite support. When $\gamma$ takes $n$ distinct values $\gamma_1,\ldots,\gamma_n$, such an extension requires proving that the coupled ODE system for $g^{\gamma_1},\ldots,g^{\gamma_n}$ admits a positive solution on $[0,T]$ and establishing suitable bounds for that solution. For general distributions, discrete approximations provide a possible approach, whose convergence requires further study.
\end{remark}
\subsection{Special case with one possible risk aversion}
For a degenerate risk aversion distribution concentrated at $\gamma$, we have $\varepsilon(t, \Gamma) \equiv \gamma$, which simplifies the time derivative of $g^{\gamma}(t)$ into an explicit expression:
\begin{equation}\label{37}
	\begin{aligned}	
	g_{t}^{\gamma}(t) =& \biggl[\frac{\rho+\lambda(t)}{\gamma}-\frac{(1-\gamma)(\mu-r_0)^2}{2\sigma^{2}\gamma^2}-\frac{(1-\gamma)(r_0+\eta(t))}{\gamma}\biggr]g^{\gamma}(t)\\
	&-(1-bB(t))^{1-\frac{1}{\gamma}}-\eta(t)^{1-\frac{1}{\gamma}}\lambda(t)^{\frac{1}{\gamma}},\quad g^{\gamma}(T)=1.
    \end{aligned}
\end{equation}
Furthermore, (\ref{37}) admits a unique closed-form solution:
\begin{equation}\label{38}
\begin{aligned}
g^\gamma(t)
=&\int_t^T
\Bigl[
(1-bB(s))^{1-\frac{1}{\gamma}}
+\eta(s)^{1-\frac{1}{\gamma}}
 \lambda(s)^{\frac{1}{\gamma}}
\Bigr]\\
&\times
\exp\Biggl\{
\int_t^s
\Biggl[
\frac{(1-\gamma)(\mu-r_0)^2}{2\sigma^2\gamma^2}
+\frac{(1-\gamma)(r_0+\eta(u))}{\gamma}
-\frac{\rho+\lambda(u)}{\gamma}
\Biggr]\mathrm{d}u
\Biggr\}\mathrm{d}s\\
&+\exp\Biggl\{
\int_t^T
\Biggl[
\frac{(1-\gamma)(\mu-r_0)^2}{2\sigma^2\gamma^2}
+\frac{(1-\gamma)(r_0+\eta(u))}{\gamma}
-\frac{\rho+\lambda(u)}{\gamma}
\Biggr]\mathrm{d}u
\Biggr\}.
\end{aligned}
\end{equation}
(\ref{38}) implies that $g^\gamma\in C^1([0,T])$
and is bounded above and away from zero on $[0,T]$. The candidate equilibrium strategies under power utility
are given explicitly by
\begin{equation}\label{39}
	\begin{aligned}	
		&\hat{\pi}(t,x,h)=\frac{\mu-r_0}{\sigma^{2}} \cdot \frac{x+A(t)+B(t)h}{\gamma},\\
		&\hat{c}(t,x,h)=\frac{x+A(t)+B(t)h}{g^\gamma(t)(1-bB(t))^{\frac{1}{\gamma}}}+h,\\
		&\hat{p}(t,x,h)=\eta(t)\biggl[\biggl(\frac{\eta(t)}{\lambda(t)}\biggr)^{-\frac{1}{\gamma}}\bigl(g^\gamma(t)\bigr)^{-1} (x+A(t)+B(t)h)-x\biggr],
	\end{aligned}
\end{equation}
where $A(t)$, $B(t)$, and $g^\gamma(t)$ are given by (\ref{30}), (\ref{31}), and (\ref{38}), respectively. 

The admissibility conditions in
Definition~\ref{def:admissible-control}
and the assumptions of
Theorem~\ref{thm:verification-3.4}
can then be verified by the same arguments as in the proof of
Proposition~\ref{prop:two-point-equilibrium}.
In order not to make the paper too lengthy, we omit the details here. It follows from Theorem~\ref{thm:verification-3.4}
that the candidate strategies in (\ref{39}) form an equilibrium strategy.

\begin{remark}\label{remark4}
Under the degenerate setting
$\varepsilon(t,\Gamma)\equiv\gamma$, our model with
random risk aversion reduces to the classical model
under constant risk aversion $\gamma$.
The strategies in (\ref{39}) recover those in
Theorem~3.1 of \citet{Liu20} when the risk-free rate,
the expected return, and the volatility of the risky
asset in their model are constant.
\end{remark}

\section{Numerical analysis}\label{sec5}
In this section, we conduct some numerical analyses to demonstrate the effects of random risk aversion and habit formation on equilibrium strategies. For the numerical illustration, we borrow some baseline parameter
values from \citet{Liu20}, who study the corresponding optimal
decisions under constant risk aversion.
We consider an agent aged between $20$ and $60$, with $t$
denoting age and $T=60$. The mortality intensity and labor income are specified as
$\lambda(t)=0.000959-0.00012t+0.000008t^2$
and $i(t)=67569\mathrm{e}^{0.075(t-20)}$, respectively,
for $t\in[20,60]$.
The initial state is given by $X(20)=x_0$ and $H(20)=H_0$.
Following \citet{Liu20}, we assume $\eta(t)=\lambda(t)$.

Risk aversion follows a two-point distribution,
\[
\mathbb P(\gamma=\gamma_1)=p_1,
\quad
\mathbb P(\gamma=\gamma_2)=1-p_1.
\]
Unless otherwise stated, we set $\gamma_1=2$, $\gamma_2=4$,
and $p_1=0.5$.
The remaining baseline parameter values are reported
in Table~\ref{table1}. We simulate $10{,}000$ sample paths of the state processes
using Monte Carlo and compute the equilibrium investment,
consumption, and life insurance strategies along these paths. Figures~\ref{fig:probability-effects}--\ref{fig:habit-formation-effects} present the sample means of these strategies at each age.
\begin{table}[!htbp]
	\centering
	\tbl{Baseline parameter values.}
	{\begin{tabular}{lcccc}
			\toprule
			Symbol & $r_0$ & $\mu$ & $\sigma$ & $\rho$ \\
			Value & 0.026266 & 0.299667 & 2.47235 & 0.1085 \\
			\midrule
			Symbol & $x_0$ & $H_0$ & $a$ & $b$ \\
			Value & 270276 & $0.11x_0$ & 0.2 & 0.1 \\
			\bottomrule
	\end{tabular}}
	\label{table1}
\end{table}

\subsection{Sensitivity analysis}
In this section, we examine the effects of the risk-aversion distribution and habit parameters on the equilibrium strategies, varying one parameter at a time while holding the others at their baseline values.
\subsubsection{Effects of the risk-aversion distribution}

We first examine how the probability weights of the
risk-aversion distribution affect the equilibrium strategies.
We fix $\gamma_1=2$, $\gamma_2=4$ and consider $p_1\in\{0.2,0.5,0.8\}$ with $p_2=1-p_1$.

\begin{figure}[!htbp]
	\centering
	\includegraphics[width=\textwidth]{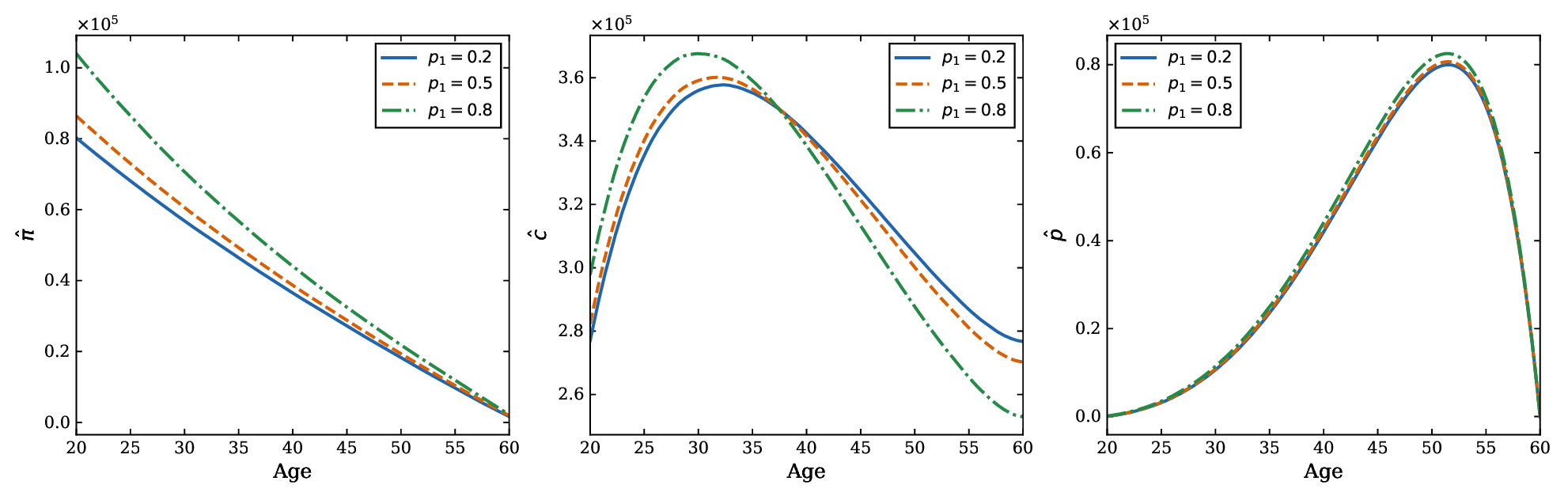}
    \caption{Effects of $p_1$ on equilibrium investment,
	consumption, and life insurance, with
	$\gamma_1=2$ and $\gamma_2=4$.}
    \label{fig:probability-effects}
\end{figure}

Figure~\ref{fig:probability-effects} illustrates the effects
of $p_1$ on the equilibrium strategies.
We observe that the agent invests more in the risky asset
as $p_1$ increases.
This is because a larger $p_1$ places more weight on the
lower risk-aversion coefficient, making the agent more
willing to invest in the risky asset.
Moreover, for each fixed value of $p_1$, the agent
gradually reduces the amount invested in the risky asset
with age.
A similar downward trend is reported by \citet{Des23}
for the proportion of wealth invested in the risky asset
under power utility.
The differences between the three investment curves
also become smaller as the agent gets older.

For consumption, we observe that the agent first increases
and then reduces consumption as she gets older, reaching the
highest level around age $30$.
A similar pattern is reported in Figure~5 of
\citet{Liu20} for $a=0.2$ and $b=0.1$
under constant risk aversion.
Moreover, as $p_1$ increases, the agent consumes more
at younger ages but less at older ages, and reaches
the highest consumption level earlier.
This suggests that, when more weight is placed on the
lower risk-aversion coefficient, the agent allocates
more consumption to the earlier stages of life.

For life insurance, we observe that the agent first increases
and then reduces premium payments as age increases, reaching the
highest level around ages $51$--$53$.
A similar pattern in life insurance purchases is reported
in Figures~2(b) and~2(e) of \citet{Wang24}
for policyholders in the critical illness and healthy
states, respectively. Moreover, as $p_1$ increases, the agent pays slightly
higher premiums near the peak, although the three curves
remain close.
This suggests that, under the baseline parameters,
changes in $p_1$ affect the agent's investment and
consumption decisions more noticeably than life
insurance decisions.

\subsubsection{Effects of habit formation} 

We next examine the effect of $a$
on the equilibrium strategies.
In the habit dynamics
$\mathrm dH(t)=[bc(t)-aH(t)]\,\mathrm dt$,
a smaller $a$ implies greater persistence of past consumption
in the agent's habit level. We consider $a\in\{0.2,0.3,0.4\}$ and fix $b=0.1$,
$\gamma_1=2$, $\gamma_2=4$, and $p_1=p_2=0.5$.
All other parameters remain at their baseline levels.

\begin{figure}[!htbp]
	\centering
	\includegraphics[width=\textwidth]{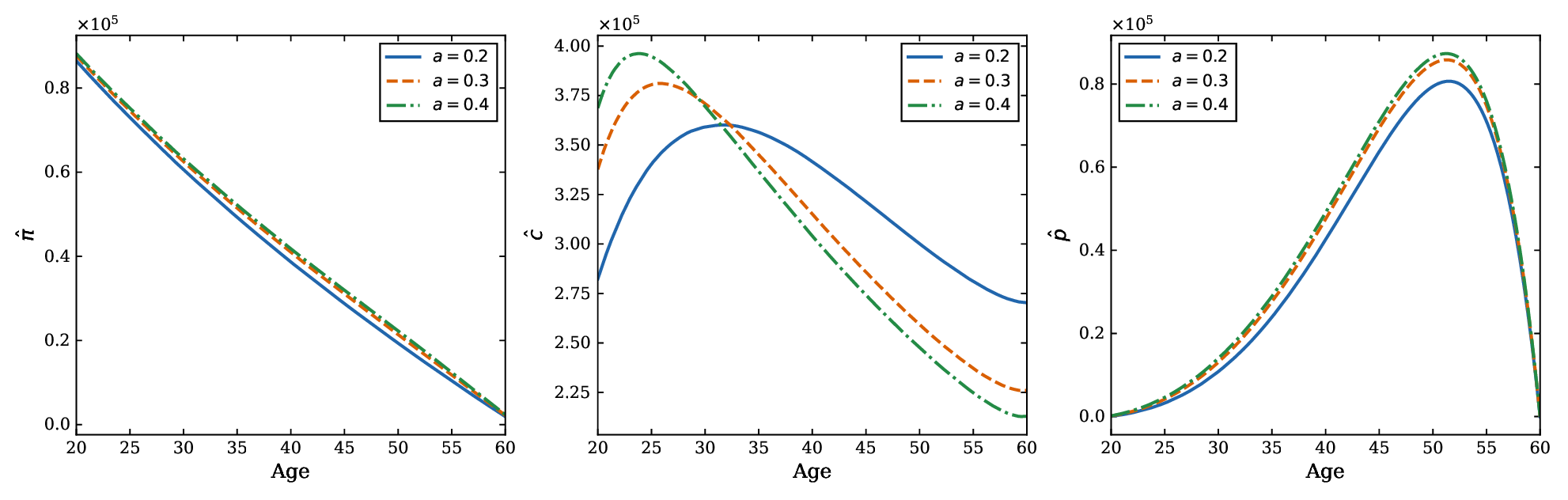}
	\caption{Effects of $a$ on equilibrium investment,
		consumption, and life insurance, with $b=0.1$,
		$\gamma_1=2$, $\gamma_2=4$, and $p_1=p_2=0.5$.}
	\label{fig:habit-decay-effects}
\end{figure}

Figure~\ref{fig:habit-decay-effects} illustrates the effects
of $a$ on the equilibrium strategies.
As $a$ increases, the agent invests slightly more in the
risky asset, although the three investment curves remain close.
For each fixed value of $a$, the agent gradually reduces
the amount invested in the risky asset with age. A similar downward trend is observed in Figure~7 of \citet{Liu20}.

For consumption, we observe that the agent first increases
and then reduces consumption with age.
As $a$ increases, the agent consumes more at younger ages
and reaches the highest consumption level earlier.
At older ages, however, the agent consumes less when $a$
is larger. This is consistent with the habit dynamics: a higher $a$
reduces the effect of past consumption on the habit level.

For life insurance, we observe that the agent first increases
and then reduces premium payments with age, reaching the
highest level around age $51$. As $a$ increases, the agent generally pays higher premiums, especially near the peak. In particular, the increase in premiums from $a=0.3$ to $a=0.4$
is smaller than that from $a=0.2$ to $a=0.3$. 

We also examine the effects of the habit formation
parameter $b$ on the equilibrium strategies.
We fix $a=0.2$ and consider $b\in\{0.07,0.10,0.13\}$,
with $\gamma_1=2$, $\gamma_2=4$, and $p_1=p_2=0.5$.
The remaining parameters are kept at their baseline values.

\begin{figure}[!htbp]
	\centering
	\includegraphics[width=\textwidth]{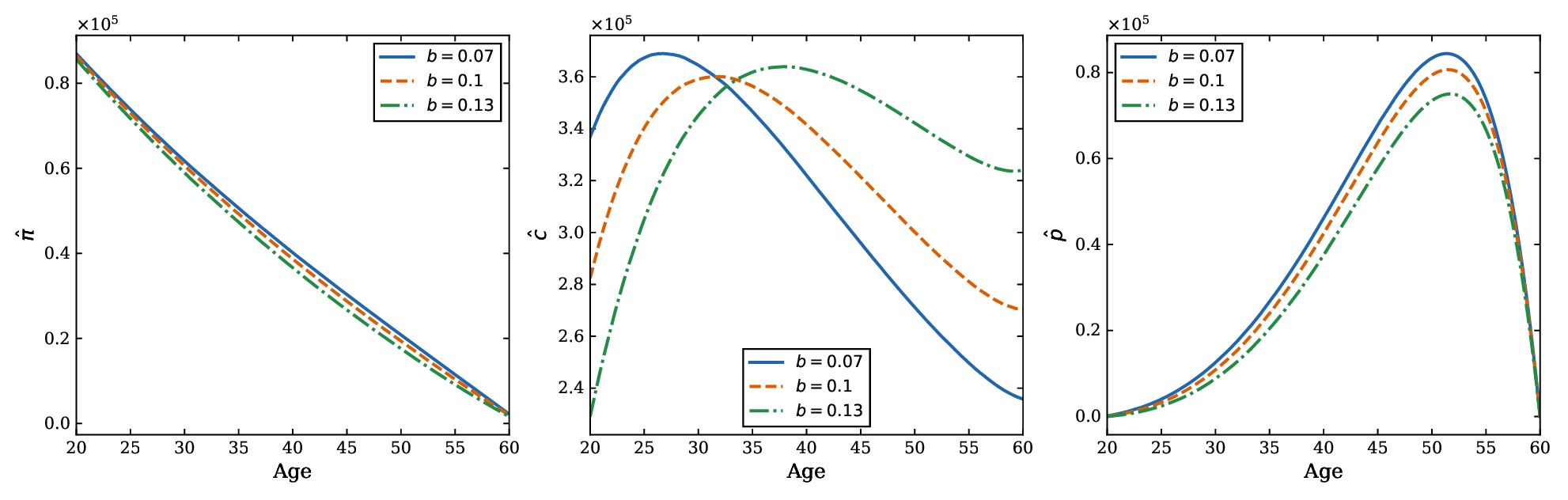}
	\caption{Effects of $b$ on equilibrium investment,
		consumption, and life insurance, with $a=0.2$,
		$\gamma_1=2$, $\gamma_2=4$, and $p_1=p_2=0.5$.}
	\label{fig:habit-formation-effects}
\end{figure}

Figure~\ref{fig:habit-formation-effects} illustrates the
effects of $b$ on the equilibrium strategies.
We observe that the agent invests slightly less in the
risky asset as $b$ increases, although the three investment
curves remain close.
For each fixed value of $b$, the agent gradually reduces
the amount invested in the risky asset with age.

For consumption, the agent first increases and then reduces
consumption with age.
As $b$ increases, the agent consumes less at younger ages
but more at older ages, and reaches the highest consumption
level later.
The peak occurs around ages $27$, $32$, and $38$ for
$b=0.07$, $0.10$, and $0.13$, respectively.
A larger $b$ means that current consumption contributes more
to future habit levels. This suggests that the agent consumes less early in life
to limit future habit levels.

The agent's life insurance premiums also first increase
and then decrease with age, reaching their highest level
around ages $51$--$52$.
This pattern is consistent with Figure~6 of
\citet{Liu20} for the case $a>b$.
Moreover, as $b$ increases, the agent generally pays
lower premiums.
In particular, the differences between the three curves
are larger near the peak.

Comparing Figures~\ref{fig:habit-decay-effects}
and~\ref{fig:habit-formation-effects}, we find that
$a$ and $b$ affect the agent's decisions in opposite
directions under the baseline parameters.
A larger $a$ is associated with higher investment
and premiums, as well as higher consumption at younger
ages and lower consumption at older ages.
A larger $b$ produces the opposite pattern.

\subsection{Welfare loss from using expected risk aversion}
\label{subsec:welfare-loss-dispersion}
In this subsection, we examine the welfare loss when the agent replaces random risk
aversion with its expected value when choosing investment,
consumption, and life insurance. To keep expected risk aversion
unchanged, we set
\[
\gamma_1=3-d,\quad \gamma_2=3+d,\quad p_1=p_2=0.5,
\quad 0\leq d\leq1.5.
\]
We denote this distribution by $\Gamma_d$, which has mean $3$
and standard deviation $d$. A larger $d$ means that the two possible values are further apart. When $d=0$, risk aversion is constant. When $d=1$, we recover the baseline values $\gamma_1=2$ and $\gamma_2=4$.

For given $a$ and $b$, we compare the equilibrium strategy
$\hat\alpha_d$ under $\Gamma_d$ with the strategy $\bar\alpha$
obtained by fixing risk aversion at $3$ in \eqref{39}.
We evaluate welfare under $\Gamma_d$ for
both strategies at age $t_0=20$, with the same initial wealth $x_0$ and
habit level $H_0$.

For $\alpha\in\{\hat\alpha_d,\bar\alpha\}$, the agent's welfare is
\begin{equation}\label{eq:welfare-common-criterion}
	J_{\Gamma_d}^{\alpha}(t_0,x_0,H_0)
	=\sum_{i=1}^{2}p_i
	\left[
	(1-\gamma_i)y^{\alpha,\gamma_i}(t_0,x_0,H_0)
	\right]^{\frac{1}{1-\gamma_i}},
\end{equation}
where $y^{\alpha,\gamma_i}$ is the expected discounted utility
under strategy $\alpha$ and risk aversion $\gamma_i$. 

By Theorem~\ref{thm:verification-3.4}, the equilibrium strategy in Proposition~\ref{prop:two-point-equilibrium} satisfies
$y^{\hat\alpha_d,\gamma_i}=Y^{\gamma_i}$ for $i=1,2$.
Evaluating $Y^{\gamma_i}$ at the initial state gives
\[
y^{\hat\alpha_d,\gamma_i}(t_0,x_0,H_0)
=\frac{z_0^{1-\gamma_i}}{1-\gamma_i}
\bigl(g^{\gamma_i}(t_0)\bigr)^{\gamma_i},
\quad i=1,2,
\]
where $z_0=x_0+A(t_0)+B(t_0)H_0$.
Substituting these expressions into
\eqref{eq:welfare-common-criterion} gives
\[
	J_{\Gamma_d}^{\hat\alpha_d}(t_0,x_0,H_0)
	=z_0\sum_{i=1}^{2}p_i
	\bigl(g^{\gamma_i}(t_0)\bigr)^{\frac{\gamma_i}{1-\gamma_i}}.
\]

We now compute welfare under $\bar\alpha$. With $\gamma=\bar\gamma=3$
in \eqref{39}, excess consumption and bequest are given by
\[
\bar c(s)-H^{\bar\alpha}(s)
=\bar\varphi(s)Z^{\bar\alpha}(s),
\quad
X^{\bar\alpha}(s)+\frac{\bar p(s)}{\eta(s)}
=\bar\zeta(s)Z^{\bar\alpha}(s),
\]
where $\bar\varphi(s)=(g(s))^{-1}(1-bB(s))^{-\frac{1}{\bar\gamma}}$ and $\bar\zeta(s)=(g(s))^{-1}(\lambda(s))^{\frac{1}{\bar\gamma}}(\eta(s))^{-\frac{1}{\bar\gamma}}$.
Under this strategy, the dynamics of $Z^{\bar\alpha}(t)$ satisfies
\[
\mathrm{d}Z^{\bar\alpha}(s)
=Z^{\bar\alpha}(s)
\bigl[\bar\kappa(s)\,\mathrm{d}s+\bar\nu(s)\,\mathrm{d}W(s)\bigr],
\]
where $\bar\kappa(s)
	=r_0+\eta(s)+\frac{\theta^2}{\bar\gamma}
	-(1-bB(s))\bar\varphi(s)-\eta(s)\bar\zeta(s)$ and $\bar\nu(s)=\frac{\theta}{\bar\gamma}$. For $i=1,2$, the moment formula for $Z^{\bar\alpha}$ gives
\[
\mathbb{E}_{t_0,x_0,H_0}
\!\left[(Z^{\bar\alpha}(s))^{1-\gamma_i}\right]
=z_0^{1-\gamma_i}
\exp\!\left\{
\int_{t_0}^{s}(1-\gamma_i)
\left(\bar\kappa(u)-\frac{\gamma_i}{2}(\bar\nu(u))^2\right)
\,\mathrm{d}u
\right\}.
\]
Using the expressions for excess consumption and bequest,
together with $X^{\bar\alpha}(T)=Z^{\bar\alpha}(T)$, we obtain
\[
\begin{aligned}
	y^{\bar\alpha,\gamma_i}(t_0,x_0,H_0)
	=&\frac{1}{1-\gamma_i}\biggl\{
	\int_{t_0}^{T} D_{t_0}(s)
	\bigl[\bar\varphi(s)^{1-\gamma_i}
	+\lambda(s)\bar\zeta(s)^{1-\gamma_i}\bigr]
	\mathbb{E}_{t_0,x_0,H_0}
	\bigl[(Z^{\bar\alpha}(s))^{1-\gamma_i}\bigr]\,\mathrm{d}s\\
	&+D_{t_0}(T)\,
	\mathbb{E}_{t_0,x_0,H_0}
	\bigl[(Z^{\bar\alpha}(T))^{1-\gamma_i}\bigr]
	\biggr\},
	\quad i=1,2,
\end{aligned}
\]
where $D_{t_0}(s) =\mathrm{e}^{-\int_{t_0}^{s} (\rho+\lambda(u))\,\mathrm{d}u}$. We then use \eqref{eq:welfare-common-criterion} to compute
$J_{\Gamma_d}^{\bar\alpha}(t_0,x_0,H_0)$.

We use welfare under the equilibrium strategy $\hat\alpha_d$ as the benchmark.
The percentage welfare loss from adopting $\bar\alpha$ is given by
\[
	L(d;a,b)
	=100\biggl(
	1-\frac{J_{\Gamma_d}^{\bar\alpha}(t_0,x_0,H_0)}
	{J_{\Gamma_d}^{\hat\alpha_d}(t_0,x_0,H_0)}
	\biggr).
\]
At $d=0$, risk aversion is constant at $\gamma=3$.
The two strategies are therefore the same, and $L(0;a,b)=0$.

To examine how consumption habits affect the welfare loss, we consider two sets of parameter values. In the left panel, we vary $a\in\{0.2,0.3,0.4\}$ while fixing $b=0.1$. In the right panel, we vary $b\in\{0.07,0.10,0.13\}$ while fixing $a=0.2$. For each parameter combination, we increase $d$ from $0$ to $1.5$ in steps of $0.05$, keeping all other parameters at their baseline values.
\begin{figure}[!htbp]
    \centering
    \includegraphics[width=\textwidth]{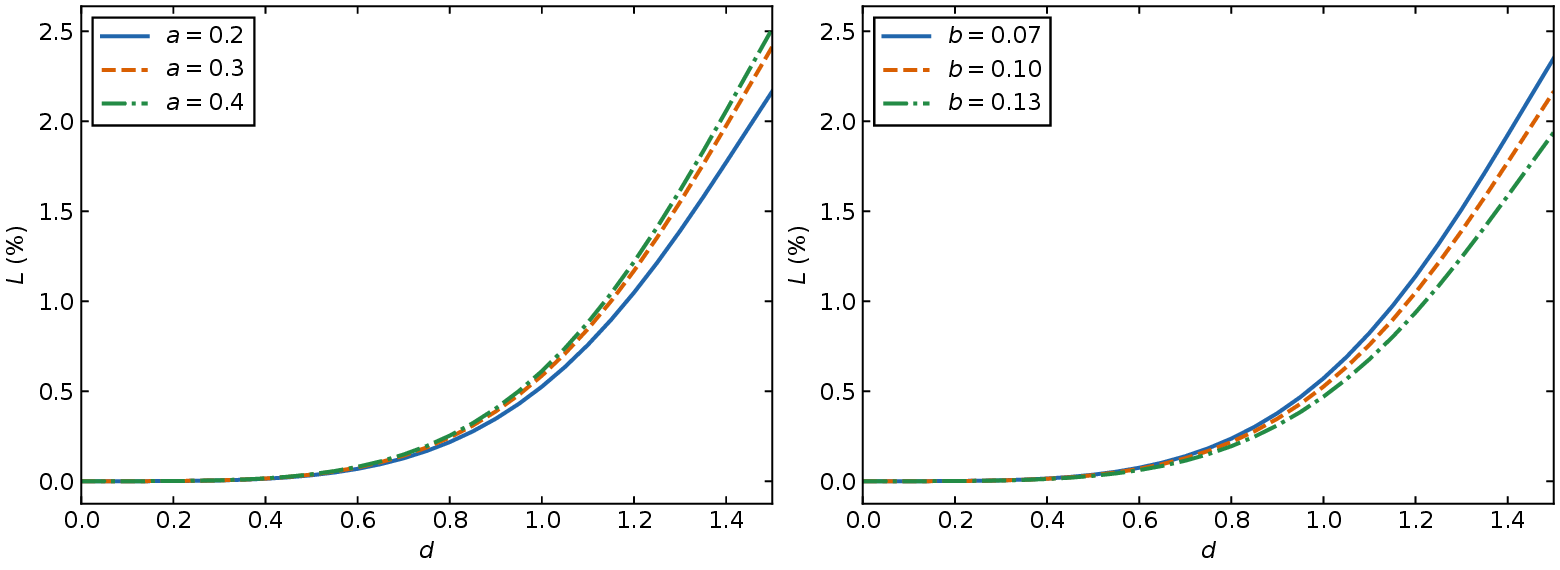}
    \caption{Effects of $a$ and $b$ on the relative welfare loss
    from using expected risk aversion, with $b=0.1$ (left)
    and $a=0.2$ (right).}
    \label{fig:welfare-loss-dispersion}
\end{figure}

Figure~\ref{fig:welfare-loss-dispersion} shows how the relative
welfare loss varies with the standard deviation $d$ of risk
aversion, with expected risk aversion held fixed at $3$.
The left panel considers three values of $a$ with $b=0.1$,
while the right panel considers three values of $b$ with $a=0.2$.
At $d=0$, the two strategies are identical and the welfare loss is zero.
For all parameter combinations and positive values of $d$
considered, the equilibrium strategy yields higher welfare
than the strategy chosen using expected risk aversion.
The welfare loss increases with $d$, indicating that using
expected risk aversion becomes more costly as the two possible
risk-aversion values move further apart.

The two habit parameters have opposite effects on the welfare
loss in these numerical examples. At each positive value of $d$
considered, the loss is higher for larger values of $a$, but lower for larger values of $b$. In both panels, the gaps between the curves are small near $d=0$ and become larger as $d$ increases.

\section{Conclusion}\label{sec6}

This paper studies a life-cycle investment, consumption,
and life insurance problem with random risk aversion and
habit formation. Using the expected certainty equivalent
framework of \citet{Des23}, we establish a verification
theorem and derive candidate equilibrium strategies in semi-closed
forms under power utility.  For a two-point risk-aversion
distribution, we prove the existence and uniqueness of
a positive solution to the coupled system for
$g^{\gamma_1}$ and $g^{\gamma_2}$ over the entire planning horizon. We then show that these candidate strategies are admissible
and satisfy the conditions of the verification theorem,
and hence constitute an equilibrium.

Numerical analyses illustrate the effects of the risk-aversion
distribution and habit formation on the equilibrium strategies.
Placing more weight on lower risk aversion leads to greater
risky investment and higher consumption at younger ages,
but lower consumption at older ages.
Under the baseline parameters, increasing $a$ and increasing
$b$ have opposite effects on risky investment, the age at
which consumption reaches its highest level, and life
insurance premiums. The numerical welfare comparison shows that the agent
loses welfare when she chooses a strategy using expected
risk aversion. With expected risk aversion held fixed,
this loss increases as the two possible risk-aversion
values move further apart. In the cases considered,
the loss also increases with $a$ and decreases with $b$,
holding other parameters fixed.

Future research could extend the model to incorporate changes
in health status that affect labor income and mortality risk.
This would allow us to examine how individuals with consumption
habits adjust their life-cycle strategies following illness
or disability, and how these adjustments depend on their
uncertain risk aversion. Another direction is to introduce stochastic labor income
to account for uncertainty about future income.
This extension would allow us to study how individuals
with existing consumption habits adjust consumption and
insurance purchases when income falls.
It would also be useful to examine how income uncertainty
changes the welfare loss from choosing a strategy based
on expected risk aversion.

\section*{Acknowledgements.}
During the preparation of this work, the authors used ChatGPT (GPT-6 Astra) to improve the readability and language of the manuscript. After using this tool,
the authors reviewed and edited the content as needed and
take full responsibility for the content of the published
article.

\section*{Financial support.}
The work of Qing Zhou is supported by the National Key R\&D Program of China (No. 2023YFA1009204). The work of Ning Wang is supported by Futures Scheme at Australian National University.
 
\section*{Competing interests.}
The authors have no potential competing or conflicting interests to declare.

\appendix
\section{Proof of Theorem \ref{thm:verification-3.4}}\label{sec:appA1}
\noindent\begin{proof}
	We adopt the approach of Theorem 3.5 in \citet{Des23} to prove the verification theorem. For full clarity, we detail the full analysis via four steps as follows.
	
	\medskip
	\noindent
	\textbf{Step 1:} 
	
	Fix an initial state $(t,x,h)$, let $D_t(s):=
	\mathrm{e}^{-\int_t^s(\rho+\lambda(u))\mathrm du}$. Since $Y^\gamma\in C^{1,2,1}$, applying It{\^o}'s formula and using (\ref{11}) yields
	\[
	\begin{aligned}
		\mathrm d\bigl[
		D_t(s)Y^\gamma
		\bigl(s,X^{\hat\alpha}(s),H^{\hat\alpha}(s)\bigr)
		\bigr]=&
		-D_t(s)\biggl[
		u^\gamma\bigl(\hat c(s)-H^{\hat\alpha}(s)\bigr)
		+\lambda(s)u^\gamma\biggl(
		X^{\hat\alpha}(s)+\frac{\hat p(s)}{\eta(s)}
		\biggr)
		\biggr] \mathrm ds\\
		&+D_t(s)\sigma\hat\pi(s)Y_x^\gamma
		\bigl(s,X^{\hat\alpha}(s),H^{\hat\alpha}(s)\bigr)
		\mathrm dW(s).
	\end{aligned}
	\]
	Since $D_t$ is bounded and
	$Y^\gamma\in L^2(X^{\hat\alpha},H^{\hat\alpha})$,
	the stochastic integral is a square-integrable martingale.
	Integrating from $t$ to $T$, using (\ref{13}),
	and taking expectations give the Feynman--Kac representation
	\begin{equation}\label{A1}
		\begin{aligned}
			Y^\gamma(t,x,h)
			&=\mathbb E_{t,x,h}\biggl[
			\int_t^T D_t(s)\biggl(
			u^\gamma\bigl(\hat c(s)-H^{\hat\alpha}(s)\bigr)\\
			&\quad+
			\lambda(s)u^\gamma\biggl(
			X^{\hat\alpha}(s)+\frac{\hat p(s)}{\eta(s)}
			\biggr)
			\biggr) \mathrm ds
			+D_t(T)u^\gamma\bigl(X^{\hat\alpha}(T)\bigr)
			\biggr]\\
			&=y^{\hat\alpha,\gamma}(t,x,h).
		\end{aligned}
	\end{equation}
	
	\medskip
	\noindent
	\textbf{Step 2:} 
	
	Setting $\alpha=\hat{\alpha}$ in (\ref{10}) and using (\ref{12}), we obtain
	\[
	\begin{aligned}
		U_t(t,x,h)=& -\mathcal{A}^{\hat{\alpha}} U(t,x,h) + K_t(t,x,h)+\mathcal{A}^{\hat{\alpha}} K(t,x,h)\\
		& - \int \iota^{\gamma}(Y^{\gamma}(t,x,h)) \biggl(Y_t^{\gamma}(t,x,h) +\mathcal{A}^{\hat{\alpha}} Y^{\gamma}(t,x,h)+u^{\gamma}(\hat{c}-h) \\
		&+\lambda(t)u^{\gamma}\biggl(x+\frac{\hat{p}}{\eta(t)}\biggr)-(\rho+\lambda(t))Y^{\gamma}(t,x,h) \biggr) \mathrm{d}\Gamma(\gamma). 
	\end{aligned}
	\]
	By plugging (\ref{11}) into the above equation, we obtain
	\[
	U_t(t,x,h)=-\mathcal{A}^{\hat{\alpha}} U(t,x,h) + K_t(t,x,h)+\mathcal{A}^{\hat{\alpha}} K(t,x,h). 
	\]
	Since $U,K\in C^{1,2,1}\cap L^2(X^{\hat\alpha},H^{\hat\alpha})$, applying It\^{o}'s formula to $U-K$ yields
	\begin{equation}\label{A3}
		\begin{aligned}
			&U\bigl(T,X^{\hat\alpha}(T),H^{\hat\alpha}(T)\bigr)
			-K\bigl(T,X^{\hat\alpha}(T),H^{\hat\alpha}(T)\bigr)\\
			=&U(t,x,h)-K(t,x,h)
			+\int_t^T \sigma\hat\pi(s)
			\bigl(U_x-K_x\bigr)
			\bigl(s,X^{\hat\alpha}(s),H^{\hat\alpha}(s)\bigr)
			\mathrm dW(s).
		\end{aligned}
	\end{equation}
	Taking expectations in (\ref{A3}) and using the terminal conditions,
	we obtain $U(t,x,h)=K(t,x,h)$. Therefore, by the definition of $K$ and (\ref{A1}),
	\begin{equation}\label{A5}
		\begin{aligned}
			U(t,x,h)=&K(t,x,h)=\int (u^{\gamma })^{-1}(Y^{\gamma }(t,x,h))\mathrm{d}\Gamma (\gamma )\\
			=&\int (u^{\gamma })^{-1}(y^{\hat {\alpha },\gamma }(t,x,h))\mathrm{d}\Gamma (\gamma )=J^{\hat {\alpha }}(t,x,h).
		\end{aligned}
	\end{equation}
	
	\medskip
	\noindent
	\textbf{Step 3:} 
	
	Since $\alpha_{\epsilon}=\alpha$ on $[t, t+\epsilon)$ and $\alpha_{\epsilon}=\hat{\alpha}$ on $[t+\epsilon, T]$, we derive the identity below by letting $\epsilon \to 0$, similarly to \citet[p.~16]{Yu23}.
	\[ 
	\begin{aligned}
		&y^{\alpha_\epsilon, \gamma}(t, x, h)\\
		=& \mathbb{E}_{t, x, h}\biggl[\int_t^{t+\epsilon}\mathrm{e}^{-\int_t^s(\rho+\lambda(\mu))\mathrm{d}\mu}\biggl(u^\gamma(c-H^{\alpha_\epsilon}(s))+\lambda(s)u^\gamma\biggl(X^{\alpha_\epsilon}(s)+\frac{p}{\eta(s)}\biggr)\biggr)\mathrm{d}s\\
		&+\int_{t+\epsilon}^T\mathrm{e}^{-\int_t^s(\rho+\lambda(\mu))\mathrm{d}\mu}\biggl(u^\gamma(\hat{c}-H^{\alpha_\epsilon}(s)) +\lambda(s)u^\gamma\biggl(X^{\alpha_\epsilon}(s)+\frac{\hat{p}}{\eta(s)}\biggr)\biggr)\mathrm{d}s\\
		&+\mathrm{e}^{-\int_t^T(\rho+\lambda(\mu))\mathrm{d}\mu}u^\gamma(X^{\alpha_\epsilon}(T))\biggr]\\ 
		=&\biggl(u^\gamma(c-H^{\alpha_\epsilon}(t))+\lambda(t)u^\gamma\biggl(X^{\alpha_\epsilon}(t)+\frac{p}{\eta(t)}\biggr)\biggr)\epsilon+o(\epsilon)\\
		&+\mathrm{e}^{-\int_t^{t+\epsilon}(\rho+\lambda(\mu))\mathrm{d}\mu}\mathbb{E}_{t, x, h}[y^{\alpha_\epsilon, \gamma}(t+\epsilon, X^{\alpha_\epsilon}(t+\epsilon), H^{\alpha_\epsilon}(t+\epsilon))],
	\end{aligned}
	\]
	where $o(\epsilon)$ denotes a higher-order infinitesimal. Using the above equation and Lemma 3.8 in \citet{Bjo14} for $t$ and $t+\epsilon$, we get
	\[ 
	\begin{aligned}
		J^{\alpha_{\epsilon}}(t, x, h) =& \mathbb{E}_{t, x, h} [J^{\alpha_{\epsilon}}(t+\epsilon, X^{\alpha_{\epsilon}}(t+\epsilon), H^{\alpha_{\epsilon}}(t+\epsilon))]\\
		&
		- \mathbb{E}_{t, x, h}\biggl[\int(u^{\gamma})^{-1}(y^{\alpha_{\epsilon}, \gamma}(t+\epsilon, X^{\alpha_{\epsilon}}(t+\epsilon), H^{\alpha_{\epsilon}}(t+\epsilon))) \mathrm{d} \Gamma(\gamma)\biggr] \notag\\
		&+ \int(u^{\gamma})^{-1}\biggl(\biggl(u^\gamma(c-H^{\alpha_\epsilon}(t))+\lambda(t)u^\gamma\biggl(X^{\alpha_\epsilon}(t)+\frac{p}{\eta(t)}\biggr)\biggr)\epsilon+o(\epsilon)\\
		&+\mathrm{e}^{-\int_t^{t+\epsilon}(\rho+\lambda(\mu))\mathrm{d}\mu}\mathbb{E}_{t, x, h}[y^{\alpha_\epsilon, \gamma}(t+\epsilon, X^{\alpha_\epsilon}(t+\epsilon), H^{\alpha_\epsilon}(t+\epsilon))]\biggr)\mathrm{d} \Gamma(\gamma).
	\end{aligned}
	\]
	Since $\alpha_{\epsilon}=\alpha$ on $[t, t+\epsilon)$, we can obtain
	\[ 
	X^{\alpha_{\epsilon}}(t+\epsilon) = X^{\alpha}(t+\epsilon), \quad H^{\alpha_\epsilon}(t+\epsilon)=H^{\alpha}(t+\epsilon), \quad X^{\alpha_\epsilon}(t)=X^{\alpha}(t).
	\]
	Furthermore, as $\alpha_{\epsilon}=\hat{\alpha}$ on $[t+\epsilon, T]$, we get by using (\ref{A5})
	\[ 
	J^{\alpha_{\epsilon}}(t+\epsilon,X^{\alpha_{\epsilon}}(t+\epsilon),H^{\alpha_{\epsilon}}(t+\epsilon)) = U(t+\epsilon,X^{\alpha}(t+\epsilon),H^{\alpha}(t+\epsilon)),
	\]
	and
	\[
	y^{\alpha_{\epsilon},\gamma}(t+\epsilon,X^{\alpha_{\epsilon}}(t+\epsilon),H^{\alpha_{\epsilon}}(t+\epsilon)) = y^{\hat{\alpha},\gamma}(t+\epsilon,X^{\alpha}(t+\epsilon),H^{\alpha}(t+\epsilon)).
	\]
	Thus, we have
	\begin{equation}\label{A6}
		\begin{aligned}
			J^{\alpha_{\epsilon}}(t, x, h) 
			=& \mathbb{E}_{t, x, h}[U(t+\epsilon,X^{\alpha}(t+\epsilon),H^{\alpha}(t+\epsilon))]\\
			&
			- \mathbb{E}_{t, x, h}\biggl[\int(u^{\gamma})^{-1}\Bigl(y^{\hat{\alpha},\gamma}(t+\epsilon,X^{\alpha}(t+\epsilon),H^{\alpha}(t+\epsilon))\Bigr) \mathrm{d} \Gamma(\gamma)\biggr] \\
			&+ \int(u^{\gamma})^{-1}\biggl(\biggl(u^\gamma(c-H^{\alpha}(t))+\lambda(t)u^\gamma\biggl(X^{\alpha}(t)+\frac{p}{\eta(t)}\biggr)\biggr)\epsilon+o(\epsilon)\\
			&+\mathrm{e}^{-\int_t^{t+\epsilon}(\rho+\lambda(\mu))\mathrm{d}\mu}\mathbb{E}_{t, x, h}\Bigl[y^{\hat{\alpha},\gamma}(t+\epsilon,X^{\alpha}(t+\epsilon),H^{\alpha}(t+\epsilon))\Bigr]\biggr)\mathrm{d} \Gamma(\gamma).
		\end{aligned}
	\end{equation}
	Moreover, combining the pseudo HJB (\ref{10}) with (\ref{A1}), we obtain
	\begin{equation}\label{A7}
		\begin{aligned}
			U_t(t,x,h)\leq&  -\mathcal{A}^\alpha U(t,x,h) + K_t(t,x,h)+\mathcal{A}^\alpha K(t,x,h)\\
			& - \int \iota^{\gamma}\Bigl(y^{\hat{\alpha}, \gamma}(t, x, h)\Bigr) \biggl(y^{\hat{\alpha}, \gamma}_t(t, x, h) +\mathcal{A}^\alpha y^{\hat{\alpha}, \gamma}(t, x, h)+u^\gamma(c-H^{\alpha}(t)) \\
			&+\lambda(t)u^\gamma\biggl(X^{\alpha}(t)+\frac{p}{\eta(t)}\biggr)-(\rho+\lambda(t))y^{\hat{\alpha}, \gamma}(t,x,h) \biggr) \mathrm{d}\Gamma(\gamma) . 
		\end{aligned}
	\end{equation}
	Following the approach of \citet{Des23}, we apply It\^{o}'s formula and take expectations to obtain the following first-order expansions:
	\begin{align}
		&\mathbb{E}_{t,x,h}[U(t+\epsilon,X^{\alpha}(t+\epsilon),H^{\alpha}(t+\epsilon))] - U(t,x,h)
		= \epsilon (U_{t}(t,x,h)+\mathcal{A}^\alpha U(t,x,h) )+ o(\epsilon),\label{A8}\\
		&\mathbb{E}_{t,x,h}[K(t+\epsilon,X^{\alpha}(t+\epsilon),H^{\alpha}(t+\epsilon))]- K(t,x,h)
		= \epsilon (K_{t}(t,x,h)+\mathcal{A}^\alpha K(t,x,h) )+ o(\epsilon),\label{A9}\\
		&\mathbb{E}_{t,x,h}\Bigl[y^{\hat{\alpha},\gamma}(t+\epsilon,X^{\alpha}(t+\epsilon),H^{\alpha}(t+\epsilon))\Bigr]- y^{\hat{\alpha},\gamma}(t,x,h)
		=\epsilon \Bigl(y_{t}^{\hat{\alpha},\gamma}(t,x,h)+\mathcal{A}^\alpha y^{\hat{\alpha},\gamma}(t,x,h)\Bigr)+ o(\epsilon).\label{A10}
	\end{align}
	Motivated by \citet[p.~17]{Yu23}, we use (\ref{A10}) to obtain the following expansion as $\epsilon \to 0:$
	\begin{align}
		&\int(u^{\gamma})^{-1}\biggl(\biggl(u^\gamma(c-H^{\alpha}(t))+\lambda(t)u^\gamma\biggl(X^{\alpha}(t)+\frac{p}{\eta(t)}\biggr)\biggr)\epsilon+o(\epsilon)\notag\\
		&+\mathrm{e}^{-\int_t^{t+\epsilon}(\rho+\lambda(\mu))\mathrm{d}\mu}\mathbb{E}_{t, x, h}\Bigl[y^{\hat{\alpha},\gamma}(t+\epsilon,X^{\alpha}(t+\epsilon),H^{\alpha}(t+\epsilon))\Bigr]\biggr)\mathrm{d} \Gamma(\gamma)\notag\\
		&-\int(u^{\gamma})^{-1}\Bigl(y^{\hat{\alpha},\gamma}(t,x,h)\Bigr)\mathrm{d} \Gamma(\gamma)\notag\\
		=&\int(u^{\gamma})^{-1}\biggl( \biggl(u^\gamma(c-H^{\alpha}(t))+\lambda(t)u^\gamma\biggl(X^{\alpha}(t)+\frac{p}{\eta(t)}\biggr)\biggr)\epsilon+o(\epsilon)\notag\\
		&+[1-(\rho+\lambda(t))\epsilon]\mathbb{E}_{t, x, h}\Bigl[y^{\hat{\alpha},\gamma}(t+\epsilon,X^{\alpha}(t+\epsilon),H^{\alpha}(t+\epsilon))\Bigr]\biggr)\mathrm{d} \Gamma(\gamma)\notag\\
		&-\int(u^{\gamma})^{-1}\Bigl(y^{\hat{\alpha},\gamma}(t,x,h)\Bigr)\mathrm{d} \Gamma(\gamma)\notag\\
		=&\int (u^{\gamma })^{-1}\Bigl( \mathbb {E}_{t,x,h}\Bigl[y^{\hat {\alpha },\gamma }(t+\epsilon,X^{\alpha }(t+\epsilon),H^{\alpha}(t+\epsilon))\Bigr]\Bigr) \mathrm{d}\Gamma (\gamma ) \label{A11}\\
		&-\int(u^{\gamma})^{-1}\Bigl(y^{\hat{\alpha},\gamma}(t,x,h)\Bigr)\mathrm{d} \Gamma(\gamma)+\int \iota^{\gamma}\Bigl(y^{\hat{\alpha}, \gamma}(t, x, h)\Bigr) \biggl(u^\gamma(c-H^{\alpha}(t))\notag\\
		&+\lambda(t)u^\gamma\biggl(X^{\alpha}(t)+\frac{p}{\eta(t)}\biggr)-(\rho+\lambda(t))y^{\hat{\alpha}, \gamma}(t,x,h) \biggr)\epsilon \mathrm{d}\Gamma(\gamma)+ o(\epsilon) \notag\\
		=&\epsilon \biggl[ \int \iota ^{\gamma } \Bigl(y^{\hat {\alpha},\gamma} (t,x,h) \Bigr)\Bigl(y_{t}^{\hat {\alpha },\gamma }(t,x,h)+\mathcal{A}^\alpha y^{\hat{\alpha}, \gamma}(t, x, h)\Bigr) \biggr]\mathrm{d} \Gamma(\gamma)\notag\\
		&+\int \iota^{\gamma}\Bigl(y^{\hat{\alpha}, \gamma}(t, x, h)\Bigr) \biggl(u^\gamma(c-H^{\alpha}(t))+\lambda(t)u^\gamma\biggl(X^{\alpha}(t)+\frac{p}{\eta(t)}\biggr)\notag\\
		&-(\rho+\lambda(t))y^{\hat{\alpha}, \gamma}(t,x,h) \biggr)\epsilon \mathrm{d}\Gamma(\gamma)+ o(\epsilon)\notag\\
		=&\epsilon \biggl[\int \iota^{\gamma}\Bigl(y^{\hat{\alpha}, \gamma}(t, x, h)\Bigr)\biggl(y_{t}^{\hat {\alpha },\gamma }(t,x,h)+\mathcal{A}^\alpha y^{\hat{\alpha}, \gamma}(t, x, h)+u^\gamma(c-H^{\alpha}(t)) \notag\\
		&+\lambda(t)u^\gamma\biggl(X^{\alpha}(t)+\frac{p}{\eta(t)}\biggr)-  (\rho+\lambda(t))y^{\hat{\alpha}, \gamma}(t,x,h) \biggr)\mathrm{d}\Gamma(\gamma)\biggr]+ o(\epsilon) \notag.
	\end{align}
	Combining (\ref{A8}), (\ref{A9}), and (\ref{A11}) with the inequality (\ref{A7}), we obtain
	\[
	\begin{aligned}
		&\mathbb{E}_{t,x,h}\bigl[U(t+\epsilon,X^{\alpha}(t+\epsilon),H^{\alpha}(t+\epsilon))\bigr]-U(t,x,h)-\mathbb{E}_{t,x,h}\bigl[K(t+\epsilon,X^{\alpha}(t+\epsilon),H^{\alpha}(t+\epsilon))\bigr]\\
		&+K(t,x,h)+ \int(u^{\gamma})^{-1}\biggl(\biggl(u^\gamma(c-H^{\alpha}(t))+\lambda(t)u^\gamma\biggl(X^{\alpha}(t)+\frac{p}{\eta(t)}\biggr)\biggr)\epsilon\\
		&+\mathrm{e}^{-\int_t^{t+\epsilon}(\rho+\lambda(\mu))\mathrm{d}\mu}\mathbb{E}_{t, x, h}\Bigl[y^{\hat{\alpha},\gamma}(t+\epsilon,X^{\alpha}(t+\epsilon),H^{\alpha}(t+\epsilon))\Bigr]\biggr)\mathrm{d} \Gamma(\gamma)\\
		&-\int(u^{\gamma})^{-1}\Bigl(y^{\hat{\alpha}, \gamma}(t, x, h)\Bigr)\mathrm{d} \Gamma(\gamma) \leq o(\epsilon).
	\end{aligned}
	\]
	Using $K(t, x, h)=\int(u^{\gamma})^{-1}(Y^{\gamma}(t, x, h)) \mathrm{d} \Gamma(\gamma)$, we can rewrite the above inequality as
	\[
	\begin{aligned}
		U(t,x,h)
		&\geq \mathbb{E}_{t,x,h}[U(t+\epsilon,X^{\alpha}(t+\epsilon),H^{\alpha}(t+\epsilon))]-\mathbb{E}_{t,x,h}[K(t+\epsilon,X^{\alpha}(t+\epsilon),H^{\alpha}(t+\epsilon))]  \\
		&+ \int(u^{\gamma})^{-1}\biggl(\biggl(u^\gamma(c-H^{\alpha}(t))+\lambda(t)u^\gamma\biggl(X^{\alpha}(t)+\frac{p}{\eta(t)}\biggr)\biggr)\epsilon\\
		&+\mathrm{e}^{-\int_t^{t+\epsilon}(\rho+\lambda(\mu))\mathrm{d}\mu}\mathbb{E}_{t, x, h}\Bigl[y^{\hat{\alpha},\gamma}(t+\epsilon,X^{\alpha}(t+\epsilon),H^{\alpha}(t+\epsilon))\Bigr]\biggr)\mathrm{d} \Gamma(\gamma)+o(\epsilon)  \\
		&= J^{\alpha_\epsilon}(t,x,h)+o(\epsilon) ,
	\end{aligned}
	\]
	here the last equality holds owing to (\ref{A6}) and 
	\[
	\begin{aligned}
		\mathbb{E}_{t,x,h}[K(t+\epsilon,X^{\alpha}(t+\epsilon),H^{\alpha}(t+\epsilon))]
		= \mathbb{E}_{t,x,h}\biggl[\int (u^{\gamma})^{-1}\Bigl(y^{\hat{\alpha},\gamma}(t+\epsilon,X^{\alpha}(t+\epsilon),H^{\alpha}(t+\epsilon))\Bigr) \mathrm{d}\Gamma(\gamma) \biggr].
	\end{aligned}
	\]
	Now note that by (\ref{A5}), we have $U(t, x, h)=J^{\hat{\alpha}}(t, x, h)$, such that
	\[
	J^{\hat{\alpha}}(t, x, h)-J^{\alpha_{\epsilon}}(t, x, h) \geq o(\epsilon),
	\]
	it follows that
	\[
	\liminf_{\epsilon \to 0} \frac{J^{\hat{\alpha}}(t, x, h)-J^{\alpha_{\epsilon}}(t, x, h)}{\epsilon} \geq 0.
	\]
	Thus, $\hat{\alpha}$ is an equilibrium control.
	
	\medskip
	\noindent
	\textbf{Step 4:} 
	
	With $\hat{\alpha}$ being an equilibrium control, we have $U(t,x,h) = V(t,x,h)$. 
	
	Thus, the proof is completed.
	
\end{proof}

\section{Proof of Proposition \ref{prop:two-point-coefficients}}\label{sec:appB}
\noindent\begin{proof}
	We first establish the existence and uniqueness of a local solution to
	(\ref{eq:g-two-point-system1}) and (\ref{eq:g-two-point-system2}) near the terminal time $T$. We then show that $g^{\gamma_1}$
	and $g^{\gamma_2}$ are uniformly bounded above and away from zero,
	which allows us to extend the solution to the entire interval $[0,T]$.
	
	\medskip
	\noindent
	\textbf{Step 1: Continuity and the local Lipschitz condition.}
	
	To write (\ref{eq:g-two-point-system1}) and (\ref{eq:g-two-point-system2}) as a two-dimensional ODE system, set
	\begin{equation}\label{eq:xi-definition}
		\xi_i(t)=\bigl(g^{\gamma_i}(t)\bigr)^{\gamma_i},
		\qquad
		g^{\gamma_i}(t)=(\xi_i(t))^{1/\gamma_i},
		\qquad i=1,2.
	\end{equation}
	Let $\boldsymbol{\xi}=(\xi_1,\xi_2)^{\mathsf T}\in(0,\infty)\times(0,\infty)$.
	With $\Gamma$ fixed, we regard $\varepsilon$, $\varphi$, $\zeta$,
	and $M^{\gamma_i}$ as functions of $(t,\boldsymbol{\xi})$ and
	write them as $\varepsilon(t,\boldsymbol{\xi})$,
	$\varphi(t,\boldsymbol{\xi})$, $\zeta(t,\boldsymbol{\xi})$,
	and $M^{\gamma_i}(t,\boldsymbol{\xi})$, respectively.
	The system becomes
	\begin{equation}\label{eq:xi-system}
		\frac{\mathrm d \boldsymbol{\xi}(t)}{\mathrm dt}
		=\boldsymbol{F}(t,\boldsymbol{\xi}(t)),
		\quad \boldsymbol{\xi}(T)=(1,1)^{\mathsf T}.
	\end{equation}
	The components of $\boldsymbol{F}=(F_1(t,\boldsymbol{\xi}),F_2(t,\boldsymbol{\xi}))^{\mathsf T}$ are
	\begin{equation}\label{eq:xi-vector-field}
		F_i(t,\boldsymbol{\xi})
		=-(1-\gamma_i)
		\bigl(M^{\gamma_i}(t,\boldsymbol{\xi})+r_0+\eta(t)\bigr)\xi_i-(\varphi(t,\boldsymbol{\xi}))^{1-\gamma_i}
		-\lambda(t)(\zeta(t,\boldsymbol{\xi}))^{1-\gamma_i},
		\, i=1,2.
	\end{equation}
	Substituting (\ref{eq:xi-definition}) into (\ref{33}) gives
	\[
	\varepsilon(t,\boldsymbol{\xi})= \frac{\sum_{j=1}^2 p_j\gamma_j
		(\xi_j)^{1/(1-\gamma_j)}}
	{\sum_{j=1}^2 p_j
		(\xi_j)^{1/(1-\gamma_j)}}.
	\]
	Since the numerator and denominator are continuously
	differentiable on $(0,\infty)\times(0,\infty)$ and the denominator is
	strictly positive, $\varepsilon$ is continuously differentiable
	with respect to $\boldsymbol{\xi}$.
	Its expression has no explicit dependence on $t$, so
	$\varepsilon$ and its first-order partial derivatives
	with respect to $\boldsymbol{\xi}$ are jointly continuous
	on $[0,T]\times(0,\infty)\times(0,\infty)$. Moreover, $\gamma_1<\varepsilon(t,\boldsymbol{\xi})<\gamma_2$.
	
	Next, (\ref{eq:phi-two-point}) becomes
	\begin{equation}\label{eq:xi-consumption-root}
		\sum_{j=1}^2p_j(\xi_j)^{\gamma_j/(1-\gamma_j)}
		(\varphi)^{-\gamma_j}
		=
		(1-bB(t))
		\sum_{j=1}^2p_j(\xi_j)^{1/(1-\gamma_j)}.
	\end{equation}
	The equation for $\zeta$ is obtained by replacing $\varphi$ with $\zeta$ and $1-bB(t)$ with $\eta(t)/\lambda(t)$. Both equations have unique positive roots, as shown in the
	discussion following (\ref{eq:phi-two-point}) and (\ref{eq:zeta-two-point}). 
	
	We now prove that $\varphi$ is continuous in $(t,\boldsymbol{\xi})$ on $[0,T]\times(0,\infty)\times(0,\infty)$. For $z>0$, define
	\begin{equation}\label{eq:xi-consumption-difference}
		G(t,\boldsymbol{\xi},z)
		=
		\sum_{j=1}^2p_j
		(\xi_j)^{\gamma_j/(1-\gamma_j)}(z)^{-\gamma_j}
		-
		(1-bB(t))
		\sum_{j=1}^2p_j(\xi_j)^{1/(1-\gamma_j)}.
	\end{equation}
	By (\ref{eq:xi-consumption-root}),
	\[
	G\bigl(t,\boldsymbol{\xi},
	\varphi(t,\boldsymbol{\xi})\bigr)=0.
	\]
	For each fixed $z>0$, $G(t,\boldsymbol{\xi},z)$ is continuous in $(t,\boldsymbol{\xi})$. For each fixed $(t,\boldsymbol{\xi})$, it is strictly decreasing in $z>0$, since
	\[
	\frac{\partial G}{\partial z}
	(t,\boldsymbol{\xi},z)
	=
	-\sum_{j=1}^2 p_j\gamma_j
	(\xi_j)^{\gamma_j/(1-\gamma_j)}
	(z)^{-\gamma_j-1}<0.
	\]
	Fix $(t_0,\boldsymbol{\xi}_0)\in[0,T]\times(0,\infty)\times(0,\infty)$
	and let $z_0=\varphi(t_0,\boldsymbol{\xi}_0)>0$.
	Given $\epsilon_0>0$, set
	$r=\min\bigl\{\epsilon_0,z_0/2\bigr\}$.
	Since $G(t_0,\boldsymbol{\xi}_0,z_0)=0$,
	strict monotonicity gives
	\[
	G(t_0,\boldsymbol{\xi}_0,z_0-r)>0,
	\qquad
	G(t_0,\boldsymbol{\xi}_0,z_0+r)<0.
	\]
	By continuity in $(t,\boldsymbol{\xi})$ at the two fixed
	values $z_0-r$ and $z_0+r$, there exists $\delta>0$ such that
	\[
	G(t,\boldsymbol{\xi},z_0-r)>0,
	\qquad
	G(t,\boldsymbol{\xi},z_0+r)<0,
	\]
	whenever $(t,\boldsymbol{\xi})\in[0,T]\times(0,\infty)\times(0,\infty)$
	and the following inequality holds:
	\[
	\sqrt{|t-t_0|^2+
		\|\boldsymbol{\xi}-\boldsymbol{\xi}_0\|^2}<\delta,
	\]
	where $\|\cdot\|$ denotes the Euclidean norm on $\mathbb{R}^2$.
	Since $G(t,\boldsymbol{\xi},z)$ is strictly decreasing
	in $z$ and vanishes at $z=\varphi(t,\boldsymbol{\xi})$,
	these inequalities imply
	\[
	z_0-r<\varphi(t,\boldsymbol{\xi})<z_0+r.
	\]
	Consequently,
	\[
	\bigl|\varphi(t,\boldsymbol{\xi})
	-\varphi(t_0,\boldsymbol{\xi}_0)\bigr|
	<r\le\epsilon_0.
	\]
	Thus $\varphi$ is continuous on
	$[0,T]\times(0,\infty)\times(0,\infty)$.
	The same argument, with $1-bB(t)$ replaced by
	$\eta(t)/\lambda(t)$, proves the continuity of $\zeta$.
	
	We next show that, for $j=1,2$, the partial derivatives
	$\partial\varphi/\partial\xi_j$ and
	$\partial\zeta/\partial\xi_j$ exist and are continuous
	on $[0,T]\times(0,\infty)\times(0,\infty)$.
	
	By (\ref{eq:xi-consumption-difference}),
	\[
	\begin{aligned}
		\frac{\partial G}{\partial\xi_j}
		(t,\boldsymbol{\xi},z)
		&=
		\frac{p_j}{1-\gamma_j}
		\biggl[
		\gamma_j
		(\xi_j)^{\gamma_j/(1-\gamma_j)-1}(z)^{-\gamma_j}
		-
		\bigl(1-bB(t)\bigr)
		(\xi_j)^{1/(1-\gamma_j)-1}
		\biggr],
		\quad j=1,2,\\
		\frac{\partial G}{\partial z}
		(t,\boldsymbol{\xi},z)
		&=
		-\sum_{j=1}^2 p_j\gamma_j
		(\xi_j)^{\gamma_j/(1-\gamma_j)}
		(z)^{-\gamma_j-1}<0.
	\end{aligned}
	\]
	Since $B$ is continuous on $[0,T]$ and the power functions
	are continuously differentiable for positive arguments,
	$G$, $\partial G/\partial\xi_j$, $j=1,2$, and
	$\partial G/\partial z$ are jointly continuous on
	$[0,T]\times(0,\infty)\times(0,\infty)\times(0,\infty)$.
	
	For each fixed $t\in[0,T]$, $G$ is continuously
	differentiable in $(\boldsymbol{\xi},z)$ on
	$(0,\infty)\times(0,\infty)\times(0,\infty)$, and
	\[
	G\bigl(t,\boldsymbol{\xi},
	\varphi(t,\boldsymbol{\xi})\bigr)=0,
	\quad
	\frac{\partial G}{\partial z}
	\bigl(t,\boldsymbol{\xi},
	\varphi(t,\boldsymbol{\xi})\bigr)<0.
	\]
	Applying the implicit function theorem
	\citep[Theorem~4]{deOliveira2013} to $-G$ shows that
	$\varphi$ is continuously differentiable with respect
	to $\boldsymbol{\xi}$, with
	\[
	\frac{\partial\varphi}{\partial\xi_j}
	(t,\boldsymbol{\xi})
	=
	-
	\frac{
		\dfrac{\partial G}{\partial\xi_j}
		\bigl(t,\boldsymbol{\xi},
		\varphi(t,\boldsymbol{\xi})\bigr)
	}{
		\dfrac{\partial G}{\partial z}
		\bigl(t,\boldsymbol{\xi},
		\varphi(t,\boldsymbol{\xi})\bigr)
	},
	\quad j=1,2.
	\]
	Since $\varphi$, $\partial G/\partial\xi_j$, and
	$\partial G/\partial z$ are continuous, and
	$\partial G/\partial z$ is nonzero at
	$(t,\boldsymbol{\xi},\varphi(t,\boldsymbol{\xi}))$,
	the above formula shows that $\partial\varphi/\partial\xi_j$
	is jointly continuous in $(t,\boldsymbol{\xi})$ on
	$[0,T]\times(0,\infty)\times(0,\infty)$, $j=1,2$.
	Applying the same steps to (\ref{eq:zeta-two-point})
	shows that $\partial\zeta/\partial\xi_j$ exists and
	is continuous in $(t,\boldsymbol{\xi})$ on
	$[0,T]\times(0,\infty)\times(0,\infty)$, for $j=1,2$.
	
	By \eqref{25.1} and \eqref{eq:xi-vector-field}, the continuity
	of $\varepsilon$, $\varphi$, $\zeta$, and their first-order
	partial derivatives with respect to $\boldsymbol{\xi}$ implies
	that $M^{\gamma_i}$, $F_i$,
	$\partial M^{\gamma_i}/\partial\xi_j$, and
	$\partial F_i/\partial\xi_j$ are jointly continuous on
	$[0,T]\times(0,\infty)\times(0,\infty)$, for $i,j=1,2$.
	
	We now verify the local Lipschitz condition. Set
	\[
	\mathcal K_0
	=
	\biggl\{
	(t,\boldsymbol{\xi}):
	0\le t\le T,\quad
	\|\boldsymbol{\xi}-(1,1)^{\mathsf T}\|\le\frac12
	\biggr\}.
	\]
	For every $(t,\boldsymbol{\xi})\in\mathcal K_0$,
	we have $\xi_1,\xi_2\ge 1/2$. Since $\partial F_i/\partial\xi_j$ is continuous
	in $(t,\boldsymbol{\xi})$ for $i,j=1,2$, the constant
	\[
	L
	=
	1+
	\biggl(
	\sum_{i=1}^2\sum_{j=1}^2
	\biggl[
	\max_{(t,\boldsymbol{\xi})\in\mathcal K_0}
	\biggl|
	\frac{\partial F_i}{\partial\xi_j}
	(t,\boldsymbol{\xi})
	\biggr|
	\biggr]^2
	\biggr)^{1/2}
	\]
	is finite.
	
	Take $(t,\boldsymbol{\xi})$ and $(t,\widetilde{\boldsymbol{\xi}})$ in $\mathcal K_0$.
	For every $s\in[0,1]$, the point $\bigl(t,\widetilde{\boldsymbol{\xi}}+s(\boldsymbol{\xi}-\widetilde{\boldsymbol{\xi}})\bigr)$ also belongs to $\mathcal K_0$. From the Lagrange mean value theorem, for each $i=1,2$
	there exists $s_i\in(0,1)$ such that
	\[
	F_i(t,\boldsymbol{\xi})
	-F_i(t,\widetilde{\boldsymbol{\xi}}) =
	\sum_{j=1}^2
	\frac{\partial F_i}{\partial\xi_j}
	\bigl(t,\widetilde{\boldsymbol{\xi}}
	+s_i(\boldsymbol{\xi}
	-\widetilde{\boldsymbol{\xi}})\bigr)
	(\xi_j-\widetilde{\xi}_j).
	\]
	Taking absolute values, we obtain
	\[
	\bigl|F_i(t,\boldsymbol{\xi})
	-F_i(t,\widetilde{\boldsymbol{\xi}})\bigr| \le
	\sum_{j=1}^2
	\biggl|
	\frac{\partial F_i}{\partial\xi_j}
	\bigl(t,\widetilde{\boldsymbol{\xi}}
	+s_i(\boldsymbol{\xi}-\widetilde{\boldsymbol{\xi}})\bigr)
	\biggr|
	\bigl|\xi_j-\widetilde{\xi}_j\bigr| \le
	\sum_{j=1}^2
	\biggl[
	\max_{(t,\boldsymbol{\xi})\in\mathcal K_0}
	\biggl|
	\frac{\partial F_i}{\partial\xi_j}
	(t,\boldsymbol{\xi})
	\biggr|
	\biggr]
	\bigl|\xi_j-\widetilde{\xi}_j\bigr|.
	\]
	By the Cauchy--Schwarz inequality,
	\[
	\bigl|F_i(t,\boldsymbol{\xi})
	-F_i(t,\widetilde{\boldsymbol{\xi}})\bigr|
	\le
	\biggl(
	\sum_{j=1}^2
	\biggl[
	\max_{(t,\boldsymbol{\xi})\in\mathcal K_0}
	\biggl|
	\frac{\partial F_i}{\partial\xi_j}
	(t,\boldsymbol{\xi})
	\biggr|
	\biggr]^2
	\biggr)^{1/2}
	\|\boldsymbol{\xi}-\widetilde{\boldsymbol{\xi}}\|,
	\quad i=1,2.
	\]
	Squaring the two bounds, summing them, and taking square roots gives
	\[ 
	\|\boldsymbol{F}(t,\boldsymbol{\xi})
	-\boldsymbol{F}(t,\widetilde{\boldsymbol{\xi}})\| \le
	\biggl(
	\sum_{i=1}^2\sum_{j=1}^2
	\biggl[
	\max_{(t,\boldsymbol{\xi})\in\mathcal K_0}
	\biggl|
	\frac{\partial F_i}{\partial\xi_j}
	(t,\boldsymbol{\xi})
	\biggr|
	\biggr]^2
	\biggr)^{1/2}
	\|\boldsymbol{\xi}-\widetilde{\boldsymbol{\xi}}\| \le
	L\|\boldsymbol{\xi}
	-\widetilde{\boldsymbol{\xi}}\|. 
	\]
	Since $\boldsymbol{F}$ is continuous on the compact
	set $\mathcal K_0$, we define
	\[
	M_0
	:=
	\max\biggl\{
	1,\
	\max_{(t,\boldsymbol{\xi})\in\mathcal K_0}
	\|\boldsymbol{F}(t,\boldsymbol{\xi})\|
	\biggr\},
	\quad
	\Delta
	:=
	\min\biggl\{T,\frac{1}{2M_0}\biggr\}>0.
	\]
	By the Picard--Lindel\"of theorem, the terminal value problem
	admits a unique continuously differentiable solution
	$\boldsymbol{\xi}$ on $[T-\Delta,T]$,
	with $(t,\boldsymbol{\xi}(t))\in\mathcal K_0$
	throughout this interval.
	In particular, $\xi_i(t)\geq 1/2$ for
	$t\in[T-\Delta,T]$ and $i=1,2$.
	
	\medskip
	\noindent
	\textbf{Step 2: A uniform positive lower bound.}
	
	Since $\partial F_i/\partial\xi_j$ is continuous on
	$[0,T]\times(0,\infty)\times(0,\infty)$ for $i,j=1,2$,
	the Lipschitz condition in Step 1 also applies near
	any point in $(0,\infty)\times(0,\infty)$, with a possibly different
	constant $L$. Let $t_*\in[0,T)$ be the left endpoint of the maximal
	positive continuation of the local solution.
	We now derive a uniform positive lower bound on $(t_*,T]$
	that is independent of $t_*$.
	
	Using $g^{\gamma_i}(t)=(\xi_i(t))^{1/\gamma_i}$,
	we combine (\ref{25.1}) and (\ref{26}) to obtain
	\begin{equation}\label{eq:g-signed-form}
		\begin{aligned}
			\frac{\mathrm d}{\mathrm dt}g^{\gamma_i}(t)
			={}&
			\biggl[
			\frac{\rho+\lambda(t)}{\gamma_i}
			+\frac{\gamma_i-1}{\gamma_i}
			\biggl(
			r_0+\eta(t)+\frac{\theta^2}{\varepsilon}
			-\frac{\gamma_i\theta^2}{2\varepsilon^2}
			\biggr)
			\biggr]g^{\gamma_i}(t)\\
			&-\frac{1}{\gamma_i}
			\biggl[
			\bigl(g^{\gamma_i}(t)\varphi\bigr)^{1-\gamma_i}
			+(\gamma_i-1)\bigl(1-bB(t)\bigr)
			g^{\gamma_i}(t)\varphi
			\biggr]\\
			&-\frac{1}{\gamma_i}
			\biggl[
			\lambda(t)
			\bigl(g^{\gamma_i}(t)\zeta\bigr)^{1-\gamma_i}
			+(\gamma_i-1)\eta(t)g^{\gamma_i}(t)\zeta
			\biggr],
			\quad i=1,2.
		\end{aligned}
	\end{equation}
	Here $\varepsilon$, $\varphi$, and $\zeta$ are evaluated
	at $\bigl(t,\boldsymbol{\xi}(t)\bigr)$.
	
	Define
	\[
	C_0
	:=
	\max_{\substack{
			i=1,2\\
			t\in[0,T],\ v\in[\gamma_1,\gamma_2]
	}}
	\biggl|
	\frac{\rho+\lambda(t)}{\gamma_i}
	+\frac{\gamma_i-1}{\gamma_i}
	\biggl(
	r_0+\eta(t)+\frac{\theta^2}{v}
	-\frac{\gamma_i\theta^2}{2v^2}
	\biggr)
	\biggr|.
	\]
	Since $\lambda$ and $\eta$ are continuous and
	$v\ge\gamma_1>0$, the expression is continuous on
	the compact set $[0,T]\times[\gamma_1,\gamma_2]$
	for each $i$. Thus $C_0$ is finite.
	
	By $\gamma_1<\varepsilon<\gamma_2$, the absolute value
	of the coefficient multiplying $g^{\gamma_i}(t)$
	in the first line of (\ref{eq:g-signed-form})
	is at most $C_0$.
	Both brackets in the last two lines are positive,
	since $\gamma_i>1$, $1-bB(t)>0$, and all the other
	factors are positive.
	Therefore,
	\[
	\frac{\mathrm d}{\mathrm dt}g^{\gamma_i}(t)
	\le C_0g^{\gamma_i}(t),
	\quad t\in(t_*,T],\quad i=1,2.
	\]
	Multiplying by $\mathrm e^{-C_0t}$ gives
	\[
	\frac{\mathrm d}{\mathrm dt}
	\bigl(\mathrm e^{-C_0t}g^{\gamma_i}(t)\bigr)
	\le0.
	\]
	Integrating from $t$ to $T$ and using
	$g^{\gamma_i}(T)=1$, we obtain
	\[
	\mathrm e^{-C_0T}
	-\mathrm e^{-C_0t}g^{\gamma_i}(t)
	\le0.
	\]
	Hence
	\begin{equation}\label{eq:g-lower-bound}
		g^{\gamma_i}(t)
		\ge \mathrm e^{-C_0(T-t)}
		\ge \mathrm e^{-C_0T}
		=: \underline g>0,
		\quad t\in(t_*,T],\quad i=1,2.
	\end{equation}
	
	\medskip
	\noindent
	\textbf{Step 3: A finite upper bound.}
	
	We first estimate $\varphi$ and $\zeta$ using
	$g^{\gamma_1}$ and $g^{\gamma_2}$.
	Fix $t\in(t_*,T]$ and let $(z,d)$ be either
	\[
	\bigl(\varphi(t,\Gamma),1-bB(t)\bigr)
	\quad\text{or}\quad
	\bigl(\zeta(t,\Gamma),\eta(t)/\lambda(t)\bigr).
	\]
	By (\ref{eq:phi-two-point}) and
	(\ref{eq:zeta-two-point}), both equations take the form
	\begin{equation}\label{eq:root-sign-form}
		\sum_{j=1}^2
		p_j\bigl(g^{\gamma_j}(t)\bigr)^{\gamma_j/(1-\gamma_j)}
		\biggl[
		\bigl(g^{\gamma_j}(t)z\bigr)^{-\gamma_j}-d
		\biggr]
		=0.
	\end{equation}
	Since $1-bB(t)$ and $\eta(t)/\lambda(t)$ are continuous
	and strictly positive on $[0,T]$, the constants
	\[
	\begin{aligned}
		\underline d
		&=
		\min_{t\in[0,T]}
		\min\bigl\{1-bB(t),\eta(t)/\lambda(t)\bigr\}>0,\\
		\overline d
		&=
		\max_{t\in[0,T]}
		\max\bigl\{1-bB(t),\eta(t)/\lambda(t)\bigr\}<\infty
	\end{aligned}
	\]
	are well defined. Set
	\[
	c_-=\min_{j=1,2}\overline d^{-1/\gamma_j}>0,
	\quad
	c_+=\max_{j=1,2}\underline d^{-1/\gamma_j}<\infty.
	\]
	
	If $z>c_+/\min_{j=1,2}g^{\gamma_j}(t)$, then
	$g^{\gamma_j}(t)z>c_+$ for $j=1,2$, and hence
	\[
	\bigl(g^{\gamma_j}(t)z\bigr)^{-\gamma_j}
	<c_+^{-\gamma_j}
	\le\underline d\le d.
	\]
	Both terms in the sum in (\ref{eq:root-sign-form})
	would be negative, contradicting the fact that their sum is zero.
	Similarly, if $z<c_-/\max_{j=1,2}g^{\gamma_j}(t)$, then
	\[
	\bigl(g^{\gamma_j}(t)z\bigr)^{-\gamma_j}
	>c_-^{-\gamma_j}
	\ge\overline d\ge d,
	\quad j=1,2.
	\]
	Both terms in the sum in (\ref{eq:root-sign-form})
	would be positive, which is also impossible.
	Therefore, using (\ref{eq:g-lower-bound}), we obtain
	\begin{equation}\label{eq:root-comparison-bounds}
		\frac{c_-}{\max_{j=1,2}g^{\gamma_j}(t)}
		\le
		\varphi(t,\Gamma),\ \zeta(t,\Gamma)
		\le
		\frac{c_+}{\min_{j=1,2}g^{\gamma_j}(t)}
		\le
		\frac{c_+}{\underline g}
		=:C_1.
	\end{equation}
	Thus $\varphi$ and $\zeta$ have a common finite upper
	bound, obtained using only the lower bound for
	$g^{\gamma_i}$.
	
	We now use these estimates to bound $g^{\gamma_i}$
	from above. Define
	\[
	C_2
	:=1+C_0
	+\max_{\substack{i=1,2\\t\in[0,T]}}
	\biggl\{
	\frac{\gamma_i-1}{\gamma_i}
	\bigl(1-bB(t)+\eta(t)\bigr)C_1
	+\frac{1+\lambda(t)}{\gamma_i}
	c_-^{1-\gamma_i}
	\biggr\},
	\]
	which is finite, and set
	\[
	R(t)=2\mathrm e^{C_2(T-t)},
	\quad 0\le t\le T.
	\]
	
	We next prove that
	\[
	g^{\gamma_j}(t)<R(t),
	\quad t\in(t_*,T],\quad j=1,2.
	\]
	We argue by contradiction. Suppose that
	$\max_{j=1,2}g^{\gamma_j}(t)\ge R(t)$
	for some $t\in(t_*,T)$. Define
	\[
	t_c:=\sup\left\{
	t\in(t_*,T):
	\max_{j=1,2}g^{\gamma_j}(t)\ge R(t)
	\right\}.
	\]
	Since $g^{\gamma_1}$, $g^{\gamma_2}$, and $R$
	are continuous and satisfy
	$g^{\gamma_j}(T)=1<R(T)=2$ for $j=1,2$,
	we have $t_c\in(t_*,T)$. By continuity and the
	definition of $t_c$, there exists $i_0\in\{1,2\}$
	such that
	\[
	g^{\gamma_{i_0}}(t_c)
	=\max_{j=1,2}g^{\gamma_j}(t_c)
	=R(t_c).
	\]
	Moreover, by the definition of $t_c$,
	\[
	g^{\gamma_j}(t)<R(t),
	\qquad t_c<t\le T,\quad j=1,2.
	\]
	It follows from (\ref{eq:root-comparison-bounds}) and
	$g^{\gamma_{i_0}}(t_c)
	=\max_{j=1,2}g^{\gamma_j}(t_c)=R(t_c)$ that
	\[
	c_-
	\le g^{\gamma_{i_0}}(t_c)\varphi(t_c,\Gamma)
	\le C_1R(t_c), \quad
	c_-
	\le g^{\gamma_{i_0}}(t_c)\zeta(t_c,\Gamma)
	\le C_1R(t_c).
	\]
	Since $1-\gamma_{i_0}<0$, we have
	\[
	\bigl(g^{\gamma_{i_0}}(t_c)
	\varphi(t_c,\Gamma)\bigr)^{1-\gamma_{i_0}}
	\le c_-^{1-\gamma_{i_0}},\quad
	\bigl(g^{\gamma_{i_0}}(t_c)
	\zeta(t_c,\Gamma)\bigr)^{1-\gamma_{i_0}}
	\le c_-^{1-\gamma_{i_0}}.
	\]
	Substituting these estimates into
	(\ref{eq:g-signed-form}) with $i=i_0$ gives
	\[
	\begin{aligned}
		\left.\frac{\mathrm d g^{\gamma_{i_0}}(t)}{\mathrm dt}
		\right|_{t=t_c}
		&\ge -C_0R(t_c)
		-\frac{\gamma_{i_0}-1}{\gamma_{i_0}}
		\bigl(1-bB(t_c)+\eta(t_c)\bigr)C_1R(t_c)
		-\frac{1+\lambda(t_c)}{\gamma_{i_0}}
		c_-^{1-\gamma_{i_0}}\\
		&\ge -(C_2-1)R(t_c),
	\end{aligned}
	\]
	where the last inequality follows from the definition
	of $C_2$ and $R(t_c)=2\mathrm e^{C_2(T-t_c)}\ge2>1$.
	Since $R'(t_c)=-C_2R(t_c)$, it follows that
	\[
	\left.\frac{\mathrm d}{\mathrm dt}
	\bigl(g^{\gamma_{i_0}}(t)-R(t)\bigr)
	\right|_{t=t_c}
	\ge R(t_c)>0.
	\]
	However, $g^{\gamma_{i_0}}(t_c)-R(t_c)=0$ and
	$g^{\gamma_{i_0}}(t)-R(t)<0$ for $t\in(t_c,T]$.
	Its derivative at $t_c$ must therefore be nonpositive.
	This contradiction proves the claim.
	
	Combining this upper bound with
	(\ref{eq:g-lower-bound}), we obtain
	\begin{equation}\label{eq:g-uniform-bounds}
		0<\underline g
		\le g^{\gamma_j}(t)
		<R(t)\le R(0)=:\overline g<\infty,
		\quad t\in(t_*,T],\quad j=1,2.
	\end{equation}
	(\ref{eq:root-comparison-bounds}) then gives
	\[
	0<\frac{c_-}{\overline g}
	\le\varphi(t,\Gamma),\ \zeta(t,\Gamma)
	\le C_1<\infty.
	\]
	
	\medskip
	\noindent
	\textbf{Step 4: Continuation to $[0,T]$.}
	
	By (\ref{eq:xi-definition}) and
	(\ref{eq:g-uniform-bounds}),
	$\boldsymbol{\xi}(t)$ remains in the compact set
	\[
	\mathcal K
	=
	\bigl[(\underline g)^{\gamma_1},
	(\overline g)^{\gamma_1}\bigr]
	\times
	\bigl[(\underline g)^{\gamma_2},
	(\overline g)^{\gamma_2}\bigr]
	\subset(0,\infty)\times(0,\infty), \quad t\in(t_*,T] .
	\]
	Since $\boldsymbol{F}$ is continuous on
	$[0,T]\times\mathcal K$, the constant
	\[
	C_3
	=
	\max_{(t,\boldsymbol{\xi})\in[0,T]\times\mathcal K}
	\|\boldsymbol{F}(t,\boldsymbol{\xi})\|
	\]
	is finite. For $t_*<u<t\le T$, (\ref{eq:xi-system}) gives
	\[
	\|\boldsymbol{\xi}(t)-\boldsymbol{\xi}(u)\|
	=
	\biggl\|
	\int_u^t
	\boldsymbol{F}(s,\boldsymbol{\xi}(s)) \mathrm ds
	\biggr\|\le
	\int_u^t
	\|\boldsymbol{F}(s,\boldsymbol{\xi}(s))\| \mathrm ds\le C_3|t-u|.
	\]
	Hence $\|\boldsymbol{\xi}(t)-\boldsymbol{\xi}(u)\|\to0$
	as $t,u\to t_*^+$.
	By the Cauchy criterion and completeness of
	$\mathbb R^2$, $\boldsymbol{\xi}(t)$ has a finite limit
	as $t \to t_*^+$. Define
	\[
	\boldsymbol{\xi}(t_*)
	:=
	\lim_{t\to t_*^+}\boldsymbol{\xi}(t).
	\]
	Since $\mathcal K$ is closed, this limit belongs to
	$\mathcal K$. 
	
	We next verify that the extended function still
	satisfies (\ref{eq:xi-system}).
	For $t>t_*$, the original solution satisfies
	\[
	\boldsymbol{\xi}(t)
	=
	(1,1)^{\mathsf T}
	-
	\int_t^T
	\boldsymbol{F}(s,\boldsymbol{\xi}(s)) \mathrm ds.
	\]
	The definition of $\boldsymbol{\xi}(t_*)$ makes
	$\boldsymbol{\xi}$ continuous on $[t_*,T]$.
	Thus $\boldsymbol{F}(t,\boldsymbol{\xi}(t))$ is also
	continuous on this interval. Taking $t\to t_*$
	in the integral identity gives
	\[
	\boldsymbol{\xi}(t_*)
	=
	(1,1)^{\mathsf T}
	-
	\int_{t_*}^T
	\boldsymbol{F}(s,\boldsymbol{\xi}(s)) \mathrm ds.
	\]
	The integral identity therefore holds throughout
	$[t_*,T]$. By the fundamental theorem of calculus,
	the extended function satisfies (\ref{eq:xi-system}),
	with a right derivative at $t_*$.
	
	Suppose that $t_*>0$.
	Since $\boldsymbol{\xi}(t_*)\in(0,\infty)\times(0,\infty)$,
	the continuity and local Lipschitz properties of
	$\boldsymbol{F}$ allow us to apply the
	Picard--Lindel\"of theorem at
	$\bigl(t_*,\boldsymbol{\xi}(t_*)\bigr)$.
	This gives a positive local solution on both sides
	of $t_*$.
	The new solution and the existing one have the same
	value at $t_*$. By local uniqueness, they are equal
	on a common interval to the right of $t_*$.
	We can therefore use the new solution to extend the existing positive solution to the left of $t_*$. This contradicts the definition of $t_*$ as the left
	endpoint of the maximal interval on which the solution
	exists and remains positive.
	Hence $t_*=0$, and the extension to the endpoint established
	above yields a positive solution on $[0,T]$.
	
	Local uniqueness ensures that the solution $\boldsymbol{\xi}$ on $[0,T]$ is unique. By (\ref{eq:xi-definition}), the functions
	$g^{\gamma_i}(t)=\xi_i(t)^{1/\gamma_i}$, $i=1,2$,
	are uniquely determined, strictly positive,
	and continuously differentiable on $[0,T]$. By continuity, the bounds in Steps 2 and 3 extend to $t=0$,
	so $g^{\gamma_i}$, $i=1,2$, $\varphi(\cdot,\Gamma)$,
	and $\zeta(\cdot,\Gamma)$ are bounded above and away
	from zero on $[0,T]$.
	This proves the proposition.
\end{proof}

\section{Proof of Proposition~\ref{prop:two-point-equilibrium}}\label{sec:appC}
\noindent\begin{proof}
	We first verify the admissibility conditions from Definition \ref{def:admissible-control}.
	
	First, the candidate strategy $\hat{\alpha}$ given in
	(\ref{22.1}), (\ref{eq:optimal-consumption}) and
	(\ref{eq:optimal-insurance}) is continuous by the continuity
	of the coefficient functions established in the proof of
	Proposition~\ref{prop:two-point-coefficients}.
	
	Substituting the candidate strategy $\hat{\alpha}$ into (\ref{3}), we obtain
	\begin{equation}\label{pro4.2-1}
		\begin{aligned}
			\mathrm dX^{\hat\alpha}(s)
			={}\Bigg[
			(r_0&+\eta(s))X^{\hat\alpha}(s)
			+i(s)-H^{\hat\alpha}(s)\\
			&+
			\left(
			\frac{\theta^2}{\varepsilon(s,\Gamma)}
			-\varphi(s,\Gamma)-\eta(s)\zeta(s,\Gamma)
			\right)
			\left(
			X^{\hat\alpha}(s)+A(s)+B(s)H^{\hat\alpha}(s)
			\right)
			\Bigg]\mathrm ds\\
			&+
			\frac{\theta}{\varepsilon(s,\Gamma)}
			\left(
			X^{\hat\alpha}(s)+A(s)+B(s)H^{\hat\alpha}(s)
			\right)\mathrm dW(s).
		\end{aligned}
	\end{equation}
	Similarly, (\ref{2.1}) becomes
	\begin{equation}\label{pro4.2-2}
		\begin{aligned}
			\mathrm dH^{\hat\alpha}(s)
			=\Big[
			(b-a)H^{\hat\alpha}(s)
			+b\varphi(s,\Gamma)
			\left(
			X^{\hat\alpha}(s)+A(s)+B(s)H^{\hat\alpha}(s)
			\right)
			\Big]\mathrm ds.
		\end{aligned}
	\end{equation}
	Let $\boldsymbol{\beta}(s,x,h)$ and $\boldsymbol{\Sigma}(s,x,h)$
	denote the drift and diffusion vectors of the joint state equation.
	The continuity of the coefficient functions implies that
	$\boldsymbol{\beta}$ and $\boldsymbol{\Sigma}$ are jointly
	continuous in $(s,x,h)$ and hence Borel measurable.
	
	By Proposition~\ref{prop:two-point-coefficients}, together with the boundedness of $A,B,i,\eta$ and
	$\varepsilon(s,\Gamma)\geq\gamma_1>0$,
	the expressions for $\boldsymbol{\beta}$ and $\boldsymbol{\Sigma}$ imply that
	there exists a constant $C_4>0$ such that
	\[
	\|\beta(s,x,h)\|^2+\|\Sigma(s,x,h)\|^2
	\leq C_4(1+x^2+h^2)
	\]
	and
	\[
	\begin{aligned}
		\|\beta(s,x_1,h_1)-\beta(s,x_2,h_2)\|^2+
		\|\Sigma(s,x_1,h_1)-\Sigma(s,x_2,h_2)\|^2
		\leq C_4\bigl(|x_1-x_2|^2+|h_1-h_2|^2\bigr),
	\end{aligned}
	\]
	uniformly for $s\in[0,T]$. Thus, the linear-growth and global Lipschitz conditions hold. For each fixed initial state $(t,x,h)\in\mathcal D$,
	the initial vector $(x,h)^\top$ is deterministic,
	hence square-integrable and independent of the Brownian motion.
	Therefore, the joint state equation admits a unique strong solution
	$(X^{\hat\alpha},H^{\hat\alpha})$ on $[t,T]$
	by Theorem~5.2.1 of \citet{Oksendal03}.
	
	We next verify Condition~(3) of
	Definition~\ref{def:admissible-control}. Fix $(t,x,h)\in\mathcal D$,
	by (\ref{eq:optimal-consumption}) and
	(\ref{eq:optimal-insurance}),
	\[
	\begin{aligned}
		\hat c(s)-H^{\hat\alpha}(s)
		&=\varphi(s,\Gamma)
		\bigl(X^{\hat\alpha}(s)+A(s)+B(s)H^{\hat\alpha}(s)\bigr),\\
		X^{\hat\alpha}(s)+\frac{\hat p(s)}{\eta(s)}
		&=\zeta(s,\Gamma)
		\bigl(X^{\hat\alpha}(s)+A(s)+B(s)H^{\hat\alpha}(s)\bigr).
	\end{aligned}
	\]
	Since $\varphi(s,\Gamma)>0$ and $\zeta(s,\Gamma)>0$,
	it suffices to establish the positivity of their common factor.
	To this end, define
	\[
	Z^{\hat\alpha}(s)
	:=X^{\hat\alpha}(s)+A(s)+B(s)H^{\hat\alpha}(s),
	\quad s\in[t,T].
	\]
	Then,
	\[
	\hat c(s)-H^{\hat\alpha}(s)
	=\varphi(s,\Gamma)Z^{\hat\alpha}(s),
	\qquad
	X^{\hat\alpha}(s)+\frac{\hat p(s)}{\eta(s)}
	=\zeta(s,\Gamma)Z^{\hat\alpha}(s).
	\]
	Moreover, $A(T)=B(T)=0$ implies
	$X^{\hat\alpha}(T)=Z^{\hat\alpha}(T)$.
	Using (\ref{30})--(\ref{31}) and (\ref{pro4.2-1})--(\ref{pro4.2-2}),
	we obtain
	\begin{equation}\label{z}
		\mathrm dZ^{\hat\alpha}(s)
		=\kappa(s)Z^{\hat\alpha}(s) \mathrm ds
		+\nu(s)Z^{\hat\alpha}(s)\mathrm dW(s),
	\end{equation}
	where 
	\[
	\kappa(s)
	:=r_0+\eta(s)+\frac{\theta^2}{\varepsilon(s,\Gamma)}
	-(1-bB(s))\varphi(s,\Gamma)-\eta(s)\zeta(s,\Gamma),\quad
	\nu(s)
	:=\frac{\theta}{\varepsilon(s,\Gamma)}.
	\]
	Since $\kappa$ and $\nu$ are continuous and bounded on $[t,T]$,
	the drift and diffusion coefficients in \eqref{z} satisfy
	the global Lipschitz and linear-growth conditions.
	Thus, \eqref{z} admits a unique strong solution for any
	deterministic initial value. Since $(t,x,h)\in\mathcal D$, its initial value satisfies
	\[
	z:=Z^{\hat\alpha}(t)=x+A(t)+B(t)h>0.
	\]
	Define
	\[
	\widetilde Z(s)
	:=z\exp\left\{
	\int_t^s\left(\kappa(u)-\frac12(\nu(u))^2\right)\mathrm du
	+\int_t^s\nu(u) \mathrm dW(u)
	\right\}.
	\]
	Applying It\^{o}'s formula gives
	\[
	\begin{aligned}
		\mathrm d\widetilde Z(s)
		={}&\widetilde Z(s)
		\left(\kappa(s)-\frac12\nu(s)^2\right)\mathrm ds
		+\widetilde Z(s)\nu(s) \mathrm dW(s)
		+\frac12\widetilde Z(s)\nu(s)^2 \mathrm ds\\
		={}&\kappa(s)\widetilde Z(s) \mathrm ds
		+\nu(s)\widetilde Z(s) \mathrm dW(s).
	\end{aligned}
	\]
	Moreover, $\widetilde Z(t)=z=Z^{\hat\alpha}(t)$.
	Hence, $\widetilde Z$ and $Z^{\hat\alpha}$ satisfy
	the same linear SDE with the same initial condition.
	By uniqueness of the strong solution to (\ref{z}),
	we obtain
	\[
	Z^{\hat\alpha}(s)
	=z\exp\left\{
	\int_t^s\left(\kappa(u)-\frac12(\nu(u))^2\right)\mathrm du
	+\int_t^s\nu(u) \mathrm dW(u)
	\right\},
	\quad s\in[t,T],\quad\text{a.s.}
	\]
	Since $z>0$, it follows that $Z^{\hat\alpha}(s)>0$
	for all $s\in[t,T]$ almost surely.
	Together with $\varphi(s,\Gamma)>0$ and $\zeta(s,\Gamma)>0$ for all $s\in[t,T]$ a.s., we have
	\[
	\hat c(s)-H^{\hat\alpha}(s)>0,
	\qquad
	X^{\hat\alpha}(s)+\frac{\hat p(s)}{\eta(s)}>0,
	\quad s\in[t,T],\quad\text{a.s.},
	\]
	Moreover, $A(T)=B(T)=0$ gives $ X^{\hat\alpha}(T)=Z^{\hat\alpha}(T)>0$ a.s.
	Therefore, Condition~(3) holds.
	
	Finally, we verify Condition~(4). Using the explicit expression for $Z^{\hat\alpha}(s)$,
	we obtain, for each $q\in\mathbb R$, 
	\[
	\begin{aligned}
		\mathbb E_{t,x,h}\bigl[
		\bigl(Z^{\hat\alpha}(s)\bigr)^q
		\bigr]=&
		\bigl(x+A(t)+B(t)h\bigr)^q
		\exp\biggl\{
		\int_t^s 
		q\kappa(u)+\frac{q(q-1)}{2}(\nu(u))^2
		\mathrm du
		\biggr\}.
	\end{aligned}
	\]
	For each fixed $q\in\mathbb{R}$, the boundedness of the
	coefficients implies that the integrand in the exponent
	is bounded above by a constant $C_q>0$.
	Since $x+A(t)+B(t)h>0$, we obtain
	\begin{equation}\label{eq:Z-moment-bound}
		\sup_{s\in[t,T]}
		\mathbb E_{t,x,h}\bigl[
		\bigl(Z^{\hat\alpha}(s)\bigr)^q
		\bigr]
		\leq
		\bigl(x+A(t)+B(t)h\bigr)^q
		\mathrm e^{C_q(T-t)}
		<\infty,
		\quad q\in\mathbb R.
	\end{equation} 
	By Proposition~\ref{prop:two-point-coefficients},
	$\varphi(\cdot,\Gamma)$ and $\zeta(\cdot,\Gamma)$
	are bounded away from zero. Using
	\[
	\hat c(s)-H^{\hat\alpha}(s)
	=\varphi(s,\Gamma)Z^{\hat\alpha}(s),
	\qquad
	X^{\hat\alpha}(s)+\frac{\hat p(s)}{\eta(s)}
	=\zeta(s,\Gamma)Z^{\hat\alpha}(s),
	\]
	together with $X^{\hat\alpha}(T)=Z^{\hat\alpha}(T)$,
	$u^\gamma(z)=-z^{1-\gamma}/(\gamma-1)$,
	and (\ref{eq:Z-moment-bound}) with $q=1-\gamma$,
	we obtain 
	\[
	\left|y^{\hat\alpha,\gamma}(t,x,h)\right|
	\leq C_\gamma\left(
	\int_t^T \mathbb E_{t,x,h}\left[
	\bigl(Z^{\hat\alpha}(s)\bigr)^{1-\gamma}
	\right]\mathrm ds
	+
	\mathbb E_{t,x,h}\left[
	\bigl(Z^{\hat\alpha}(T)\bigr)^{1-\gamma}
	\right]
	\right)<\infty,
	\]
	for $\gamma\in\{\gamma_1,\gamma_2\}$,
	where $C_\gamma>0$ is a constant.
	Since the utility is strictly negative,
	$y^{\hat\alpha,\gamma}(t,x,h)\in(-\infty,0)$.
	Hence,
	\[
	\sum_{i=1}^{2}p_i
	(u^{\gamma_i})^{-1}
	\bigl(y^{\hat\alpha,\gamma_i}(t,x,h)\bigr)<\infty.
	\]
	Therefore, Condition~(4) holds, and $\hat\alpha$ is admissible.
	
	We next verify the assumptions of
	Theorem~\ref{thm:verification-3.4}.
	
	For each $\gamma\in\{\gamma_1,\gamma_2\}$,
	consider $Y^\gamma$ given by (\ref{20}).
	By Proposition~\ref{prop:two-point-coefficients},
	$g^\gamma$ is strictly positive and continuously differentiable.
	Since $A,B\in C^1([0,T])$ and
	$x+A(t)+B(t)h>0$ on $\mathcal D$,
	we have $Y^\gamma\in C^{1,2,1}(\mathcal D)$.
	
	We next verify that $Y^\gamma\in L^2(X^{\hat\alpha},H^{\hat\alpha})$.
	For each $\gamma\in\{\gamma_1,\gamma_2\}$,
	\[
	\sigma\hat\pi(s)Y_x^\gamma
	\bigl(s,X^{\hat\alpha}(s),H^{\hat\alpha}(s)\bigr)
	=
	\frac{\theta}{\varepsilon(s,\Gamma)}
	\bigl(g^\gamma(s)\bigr)^\gamma
	\bigl(Z^{\hat\alpha}(s)\bigr)^{1-\gamma}.
	\]
	Since $g^\gamma$ is bounded and
	$\varepsilon(s,\Gamma)>\gamma_1>0$,
	(\ref{eq:Z-moment-bound}) with $q=2(1-\gamma)$ yields
	\[
	\begin{aligned}
		\mathbb E_{t,x,h}\biggl[
		\int_t^T
		\bigl|
		\sigma\hat\pi(s)Y_x^\gamma
		\bigl(s,X^{\hat\alpha}(s),H^{\hat\alpha}(s)\bigr)
		\bigr|^2 \mathrm ds
		\biggr]
		\leq
		C_\gamma(T-t)
		\sup_{s\in[t,T]}
		\mathbb E_{t,x,h}\bigl[
		\bigl(Z^{\hat\alpha}(s)\bigr)^{2(1-\gamma)}
		\bigr]
		<\infty,
	\end{aligned}
	\]
	where $C_\gamma>0$ is a constant.
	Thus, $Y^\gamma\in L^2(X^{\hat\alpha},H^{\hat\alpha})$
	by Definition~\ref{def:L2-space}.
	
	We next consider $U$.
	Using the inverse utility function
	\[
	(u^\gamma)^{-1}(y)
	=\bigl((1-\gamma)y\bigr)^{\frac{1}{1-\gamma}},
	\qquad y<0,
	\]
	we obtain
	\[
	U(t,x,h)=\int (u^{\gamma})^{-1}\bigl(Y^{\gamma}(t,x,h)\bigr) \mathrm{d}\Gamma(\gamma)
	=(x+A(t)+B(t)h) \int \bigl(g^\gamma(t)\bigr)^{\frac{\gamma}{1-\gamma}}\mathrm{d}\Gamma(\gamma).
	\]
	For the two-point distribution, this becomes
	\[
	U(t,x,h)
	=(x+A(t)+B(t)h)
	\left[
	p_1\bigl(g^{\gamma_1}(t)\bigr)^{\frac{\gamma_1}{1-\gamma_1}}
	+p_2\bigl(g^{\gamma_2}(t)\bigr)^{\frac{\gamma_2}{1-\gamma_2}}
	\right].
	\]
	Since $g^{\gamma_1},g^{\gamma_2},A,B\in C^1([0,T])$
	and $g^{\gamma_1},g^{\gamma_2}>0$,
	we conclude that $U\in C^{1,2,1}(\mathcal D)$.
	Moreover,
	\begin{equation}\label{36.5}
		\sigma\hat\pi(t)U_x
		\bigl(t,X^{\hat\alpha}(t),H^{\hat\alpha}(t)\bigr)
		=
		\frac{\theta}{\varepsilon(t,\Gamma)}Z^{\hat\alpha}(t)
		\left[
		p_1\bigl(g^{\gamma_1}(t)\bigr)^{\frac{\gamma_1}{1-\gamma_1}}
		+p_2\bigl(g^{\gamma_2}(t)\bigr)^{\frac{\gamma_2}{1-\gamma_2}}
		\right].
	\end{equation}
	By Proposition~\ref{prop:two-point-coefficients} and
	$\varepsilon(t,\Gamma)>\gamma_1$,
	\[
	\sup_{t\in[0,T]}
	\left|
	\frac{\theta}{\varepsilon(t,\Gamma)}
	\left[
	p_1\bigl(g^{\gamma_1}(t)\bigr)^{\frac{\gamma_1}{1-\gamma_1}}
	+p_2\bigl(g^{\gamma_2}(t)\bigr)^{\frac{\gamma_2}{1-\gamma_2}}
	\right]
	\right|<\infty.
	\]
	Taking $q=2$ in (\ref{eq:Z-moment-bound}) yields
	\[
	\sup_{s\in[t,T]}
	\mathbb E_{t,x,h}\!\left[
	\bigl(Z^{\hat\alpha}(s)\bigr)^2
	\right]<\infty,
	\qquad (t,x,h)\in\mathcal D.
	\]
	Together with (\ref{36.5}), these estimates imply
	$U\in L^2(X^{\hat\alpha},H^{\hat\alpha})$
	by Definition~\ref{def:L2-space}.
	
	Since $K(t,x,h)=\int (u^\gamma)^{-1}\bigl(Y^\gamma(t,x,h)\bigr)\mathrm{d}\Gamma(\gamma)=U(t,x,h)$,
	the results for $U$ immediately imply that
	$K\in C^{1,2,1}(\mathcal D)$ and
	$K\in L^2(X^{\hat\alpha},H^{\hat\alpha})$.
	
	Thus, the candidate controls are admissible, and the assumptions of Theorem~\ref{thm:verification-3.4} are satisfied.
	
\end{proof}

\end{document}